\documentclass[11pt,reqno,letterpaper]{amsart}
\usepackage[T1]{fontenc}
\usepackage{lmodern,amsmath,amssymb,amsthm}
\usepackage[expansion=false]{microtype}
\usepackage[hmargin=1in,vmargin=.88in]{geometry}
\usepackage{tikz}
\usepackage[hidelinks]{hyperref}
\hypersetup{pdfauthor={Igor Kukavica and Qi Xu},pdftitle={Sharp nodal length for bounded real potentials on surfaces}}
\numberwithin{equation}{section}
\allowdisplaybreaks[1]
\newtheorem{theorem}{Theorem}[section]
\newtheorem{lemma}[theorem]{Lemma}
\newtheorem{proposition}[theorem]{Proposition}
\newtheorem{corollary}[theorem]{Corollary}
\theoremstyle{remark}
\newtheorem{remark}[theorem]{Remark}
\newcommand{\HH}{\mathcal H}
\newcommand{\RR}{\mathbb R}
\newcommand{\dd}{\,\mathrm{d}}

\newcommand{\norm}[1]{\lVert #1\rVert}
\newcommand{\R}{\mathbb R}
\newcommand{\gec}{\gtrsim}
\newcommand{\lec}{\lesssim}
\newcommand{\andand}{\qquad\text{and}\qquad}
\title[Sharp nodal length for bounded real potentials]{Sharp nodal length for bounded\\ real potentials on surfaces}
\author{Igor Kukavica}
\author{Qi Xu}
\date{}
\begin{document}
\begin{abstract}
In this paper, we establish optimal bounds for the nodal
length of nontrivial real solutions of $\Delta_g u+Vu=0$
on smooth closed connected Riemannian surfaces with bounded
real potentials. More precisely, we show that the optimal
upper bound is of order $\sqrt{A\log A}$ as $A\to\infty$,
where $\|V\|_{L^\infty}\le A$.
Using a geometric argument involving four families of rays,
we reduce the problem to estimating the average local
logarithmic growth of solutions.
To this end, we establish new regularity estimates for
viscosity subsolutions of the degenerate elliptic equation
$\min\{-\Delta v,|\nabla v|-L\}=0$ in arbitrary dimension
$n\ge2$.
We obtain sharp interior weak $L^{n/(n-1)}$ bounds not only
for the gradient but also for the supremum of the difference
quotients.
The sharpness of the nodal length bound is established
using a construction from an earlier work of the authors.
\end{abstract}
\maketitle

\section{Introduction}

Let $(M,g)$ be a smooth closed connected Riemannian surface.
For a real-valued function $u$, denote by $Z_u=\{x:u(x)=0\}$
its nodal set and by $\HH_g^1$ the one-dimensional Hausdorff
measure induced by $g$. A fundamental problem in spectral
geometry is Yau's conjecture \cite{Yau}, which predicts that
the nodal sets of Laplace eigenfunctions
\begin{align*}
 \Delta_g u+\lambda u=0
\end{align*}
satisfy
\begin{align*}
 c_g\sqrt{\lambda}\le\HH_g^1(Z_u)\le C_g\sqrt{\lambda}.
\end{align*}
In this paper, we consider the more general equation
\begin{align*}
 \Delta_g u+Vu=0,
\end{align*}
where $V$ is a bounded real-valued potential.
This equation arises, in particular, from the stationary
Schr\"odinger equation $(-\Delta_g+W)u=Eu$ by taking $V=E-W$.
We determine the optimal upper bound for the nodal length
in terms of $\|V\|_{L^\infty}$, without any sign or regularity
assumptions on $V$. Throughout the paper, we use the
continuous representative of each weak solution.

\begin{theorem}\label{Tsurface}
There exist constants $c_g,C_g>0$, depending only
on $(M,g)$, such that for every sufficiently large
$A$, the following statements hold.

\begin{itemize}
\item[(i)] For every nontrivial real-valued weak
solution $u\in W^{1,2}(M)$ of $\Delta_g u+Vu=0$
with $V\in L^\infty(M;\RR)$ and
$\|V\|_{L^\infty(M)}\le A$, we have
\begin{align}\label{EQ01}
 \HH_g^1(Z_u)\le C_g\sqrt{A\log A}.
\end{align}

\item[(ii)] There exist real-valued functions
$u,V\in C^\infty(M)$ with $u\not\equiv0$,
$\Delta_g u+Vu=0$, and
$\|V\|_{L^\infty(M)}\le A$, such that
\begin{align*}
 \HH_g^1(Z_u)\ge c_g\sqrt{A\log A}.
\end{align*}
\end{itemize}
\end{theorem}

Thus, in contrast to the eigenfunction setting, the
logarithmic factor cannot be removed even when the
potential is smooth.

The upper bound in Theorem~\ref{Tsurface} follows from
the following local estimate.
Write $B_r=B(0,r)$, denote by $\HH^1$ the Euclidean
one-dimensional Hausdorff measure, and set
$M_x(r)=\sup_{B(x,r)}|u|$.

\begin{proposition}\label{Tlocal}
Let $u$ be a nontrivial real weak solution of
$\Delta u+Vu=0$ in $B_2$, with
$V\in L^\infty(B_2;\RR)$.
Then, setting $A=1+\|V\|_{L^\infty(B_2)}$, we have
\begin{align}\label{EQ02}
 \HH^1(Z_u\cap B_1)
 \le C\left(\sqrt{A\log(1+A)}
       +\log\frac{M_0(2)}{M_0(1)}\right),
\end{align}
where $C$ is an absolute constant.
\end{proposition}

The logarithmic growth term in \eqref{EQ02} is necessary
even for harmonic functions, as seen by considering
$u(z)=\operatorname{Re}z^n$.

The study of nodal sets on surfaces goes back to the
works of Cheng \cite{Cheng} and Br\"uning \cite{Bruning}.
Donnelly and Fefferman \cite{DF1} established Yau's conjecture
for real-analytic metrics. For smooth surfaces, successive
improvements of the upper bound were obtained in
\cite{Nadirashvili,DF2,Dong,LMsurface}, followed by the
sharp upper bound in \cite{OAsurface}.
In higher dimensions, fundamental advances were made by
Hardt and Simon \cite{HS} and Logunov
\cite{LogunovUpper,LogunovLower}.
We also refer to \cite{XYZ} for recent polynomial estimates
for nodal sets in a more general setting.

An important approach to nodal set estimates is to relate
the geometry of $Z_u$ to the local growth of $u$.
The frequency function of Garofalo and Lin \cite{GL}
provides a quantitative framework for this connection;
see also Lin \cite{Lin}.
In dimension two, complex-analytic and quasiconformal
methods were employed by Nazarov, Polterovich, and Sodin
\cite{NPS} to study the distribution of signs of
eigenfunctions. The relation between nodal length and
average local growth was developed by Roy-Fortin \cite{RF}.
We also refer to \cite{KL} for nodal set
estimates under local growth conditions.

The dependence on $A$ in Theorem~\ref{Tsurface} is closely
related to quantitative unique continuation and Landis'
conjecture. For unique continuation for Schr\"odinger
equations, see Jerison and Kenig \cite{JK}; for quantitative
vanishing order estimates with more regular potentials, see
Bakri \cite{Bakri} and Zhu \cite{Zhu}.
Following the works of Meshkov \cite{Meshkov}
and Bourgain and Kenig \cite{BK}, the planar problem for
real potentials was studied by Kenig, Silvestre, and Wang
\cite{KSW}, Davey, Kenig, and Wang \cite{DKW}, and
Logunov, Malinnikova, Nadirashvili, and Nazarov \cite{LMNN}.
For planar equations with additional lower-order terms,
see Le Balc'h and Souza \cite{LBS}.
In particular, the scale $\sqrt{A\log A}$ arises in
the quantitative unique continuation estimates of
\cite{LMNN}. The sharpness of the logarithmic factor
in the planar vanishing order problem and Landis'
conjecture was established in an earlier work of the
authors \cite{KX}. Theorem~\ref{Tsurface} establishes
the corresponding optimal scale for nodal length.

Our proof begins with a geometric argument involving four
families of rays. By transversality and Rolle's theorem,
we relate the number of nodal crossings on these rays
to the variation of the direction of the gradient.
Combined with the holomorphic factorization of the
complex gradient of $u/a$, where $a$ is a positive
solution of $\Delta a+Va=0$, this yields
\begin{align*}
 \HH^1(Z_u\cap B(x,s))
 \lec s\left(1+\log\frac{M_x(2s)}{M_x(s)}\right)
\end{align*}
whenever $As^2$ is sufficiently small.
However, near zeros of high vanishing order, the logarithmic
growth $\log(M_x(2s)/M_x(s))$ may remain large even as
$s\to0^+$. Instead of seeking pointwise estimates, we
integrate the above inequality with respect to $x$ and
reduce \eqref{EQ02} to the average growth estimate
\begin{align*}
 \frac1s\int_{B_{3/2}}
 \log\frac{M_x(2s)}{M_x(s)}\dd x
 \lec\frac1s+\log\frac{M_0(2)}{M_0(1)}
\end{align*}
at the scale $s\sim(A\log(1+A))^{-1/2}$.

To establish this estimate, in Section~\ref{Supper}
we develop regularity estimates for upper semicontinuous
viscosity subsolutions of the degenerate elliptic equation
\begin{align*}
 \min\{-\Delta v,|\nabla v|-L\}=0,
\end{align*}
allowing $v$ to take the value $-\infty$.
Elliptic equations that hold only where the gradient is
large have been studied by Imbert and Silvestre \cite{IS}
and Chang-Lara and Pimentel \cite{CLP}.

A difficulty in extending the classical regularity theory
of subharmonic functions \cite{Hormander} to this setting
is the lack of control of the Laplacian as a measure.
Indeed, for $L>0$, the functions $v_j(x)=(L/j)\cos(jx_1)$
satisfy
\begin{align*}
 |\nabla v_j|\le L
 \andand
 \int_{B_2}(-\Delta v_j)_+\dd x\to\infty.
\end{align*}
We therefore take a different approach based on semiconvex
analysis and the geometry of contact sets. We use upper
contact functions of the form
\begin{align*}
 P(y)=\lambda|y-z|+c.
\end{align*}
For $y\ne z$, we have $|\nabla P(y)|=\lambda$ and
$D^2P(y)(y-z)=0$.
Combined with semiconvex approximation, these identities
allow us to exploit the viscosity condition through
first- and second-order differential inequalities on
the contact sets. By the area formula, we establish
a measure estimate relating the $(n+1)$-dimensional
parameter space $(z,\log\lambda)$ to the $n$-dimensional
contact set, where the factor $(n-1)/n$ arises from
a sharp integrated Jacobian estimate.
This yields, for subsolutions on $B_4\subset\R^n$ with
$-\infty<\sup_{B_1}v\le\sup_{B_4}v<\infty$, the optimal
weak-type estimate
\begin{align*}
 \left|\left\{x\in B_2:
 \sup_{y\in B_3\setminus\{x\}}
 \frac{v(y)-v(x)}{|y-x|}>\lambda\right\}\right|
 \lec_n
 \left(\frac{L+\sup_{B_4}v-\sup_{B_1}v}{\lambda}
 \right)^{\frac{n}{n-1}},
\end{align*}
where the supremum of the difference quotients is
understood to be $+\infty$ if $v(x)=-\infty$.
In particular, we obtain local $W^{1,p}$ regularity for
$1\le p<n/(n-1)$ and sharp estimates for the average
growth of $v$.

The remaining difficulty is that $\log|u|$ does not
in general satisfy the required viscosity inequality, since
\begin{align*}
 \Delta\log|u|=-V-|\nabla\log|u||^2
 \qquad\text{a.e. on }\{u\ne0\}.
\end{align*}
In Section~\ref{Splanar} we again use a holomorphic
factorization, but now directly for $2\partial u$ on
$\{s|\nabla u|>|u|\}$, rather than for the complex
gradient of $u/a$.
The Cauchy transform and a Lipschitz approximation
of its real part allow us to construct a function $v$
satisfying \eqref{A2EQ01} with $L\lec s^{-1}$ and
\begin{align*}
 \log\frac{M_x(2s)}{M_x(s)}
 \lec1+\sup_{B(x,2s)}v-v(x).
\end{align*}
The logarithmic modulus of continuity of the Cauchy
transform requires $As^2\log(1+s^{-1})$ to be sufficiently
small, which accounts for the scale
$s\sim(A\log(1+A))^{-1/2}$.
The estimates of Section~\ref{Supper} then yield
\eqref{EQ02}. In Section~\ref{Ssurface}, we obtain
\eqref{EQ01} by passing to isothermal coordinates
and comparing the suprema on overlapping charts.

Finally, to establish sharpness, we use the construction
from an earlier work of the authors \cite{KX}, which provides
solutions with $\|V\|_{L^\infty}\lec n^2/\log n$ of the form
$u(z)=\operatorname{Re}(z^nF(z))$ on a disk of fixed radius,
where $F$ is holomorphic and nonvanishing. The argument
principle and the coarea formula then yield a lower bound
of order $n$ for the nodal length.

\subsection*{Acknowledgments}

The authors were supported in part by the Simons grant
SFI-MPS-TSM-00025796.

The authors proposed counting nodal crossings along four
families of rays and applying Rolle's theorem between
successive crossings. In discussions with ChatGPT (OpenAI),
the AI tool suggested introducing an auxiliary function
and using a holomorphic factorization of its complex
gradient. The authors refined the choice of $w$ and
simplified the resulting proof in Section~\ref{Sfan}.

To control the average logarithmic growth of solutions,
the authors proposed establishing more general regularity
estimates in arbitrary dimensions.
The use of conical rather than quadratic contact functions
in Section~\ref{Supper} was suggested by the AI tool.
The proofs were developed through extensive mathematical
discussions, with the authors examining the arguments
in detail and leading their subsequent simplification.
AI assistance included deriving and checking estimates
and identifying applicable classical results in semiconvex
analysis and geometric measure theory.

In Section~\ref{Splanar}, the construction of $v$ was
developed with AI assistance and subsequently refined
and simplified by the authors.
The mathematical construction underlying the sharpness
result in Section~\ref{Ssharp} comes from an earlier work
of the authors \cite{KX}, and its application to nodal
length uses the argument principle and the coarea formula.

The AI tool was also used in checking, writing, and revising
the manuscript. The authors take full responsibility for
the mathematical results and the final manuscript.

\section{Length from four fans of rays}\label{Sfan}

We estimate the nodal length by counting transverse
intersections of the nodal set with four families of rays.
By Rolle's theorem, the directional derivative along a ray
vanishes between successive intersections. We use this
observation and complex-analytic estimates to control
the number of intersections in terms of the logarithmic
growth of the solution.

\begin{lemma}\label{Lfan}
Let $u\in W^{1,2}_{\rm loc}(B(x,2r))$ be a nontrivial
real weak solution of $\Delta u+Vu=0$ in $B(x,2r)$,
with $V\in L^\infty(B(x,2r);\RR)$. There are absolute
constants $c,C>0$ such that, if
$r^2\norm V_{L^\infty(B(x,2r))}\le c$, then
\begin{align}\label{EQ03}
 \HH^1(Z_u\cap B(x,r))
 \le Cr\left(1+\log\frac{M_x(2r)}{M_x(r)}\right).
\end{align}
\end{lemma}

\begin{proof}
The change of variables $y=x+rX$ replaces $V$ by $r^2V(x+rX)$ and
$\dd\HH^1(y)$ by $r\dd\HH^1(X)$. We may take $x=0$, $r=1$.
If $Z_u\cap B_1=\varnothing$ or $M_0(2)=\infty$, the estimate is immediate.

We first establish a geometric estimate for the zero set
of a real function $w$ satisfying
\begin{align}\label{EQL0104}
 w\in W^{2,p}_{\rm loc}(B_2),\quad p>2,
 \andand
 \#\{y\in\overline B_1:\nabla w(y)=0\}<\infty.
\end{align}
We then apply this estimate to $w=u/a$, where $a$ is
a suitable positive solution of $\Delta a+Va=0$ to be constructed below.

We choose four points $z\in\{\pm2e_1,\pm2e_2\}$
on $\partial B_2$ and consider the rays emanating
from these points. Denote
\begin{align*}
 \nu(y)=\frac{\nabla w(y)}{|\nabla w(y)|}
\end{align*}
whenever $\nabla w(y)\ne0$, and let
\begin{align*}
 \pi_z(y)=\frac{y-z}{|y-z|}
\end{align*}
be the unit vector pointing from $z$ to $y$.
We show that at every regular zero $y\in B_1$,
i.e., $w(y)=0$ and $\nabla w(y)\ne0$, at least one
of the four directions is transverse to $Z_w$.
More precisely, we show that
\begin{align}
\label{EQL0101}
 \max_z|\nu(y)\cdot\pi_z(y)|>\frac12.
\end{align}
Indeed, using $|\nu(y)|=1$ and parallelogram identity, we have
\begin{align*}
 \sum_z|\nu(y)\cdot(y-z)|^2
 &=\sum_{i=1}^2\bigl(
 |\nu(y)\cdot(y-2e_i)|^2
 +|\nu(y)\cdot(y+2e_i)|^2\bigr)\\
 &=4|\nu(y)\cdot y|^2
   +8\sum_{i=1}^2|\nu(y)\cdot e_i|^2
 =4|\nu(y)\cdot y|^2+8.
\end{align*}
Similarly, by parallelogram identity, we derive
\begin{align*}
 \sum_z|y-z|^2
 =\sum_{i=1}^2
   \bigl(|y-2e_i|^2+|y+2e_i|^2\bigr)
 =4|y|^2+16.
\end{align*}
Therefore, since $|y|<1$, we obtain
\begin{align*}
 \max_z|\nu(y)\cdot\pi_z(y)|^2
 &\ge
 \frac{\sum_z|y-z|^2|\nu(y)\cdot\pi_z(y)|^2}
      {\sum_z|y-z|^2}
 =\frac{\sum_z|\nu(y)\cdot(y-z)|^2}
        {\sum_z|y-z|^2}\\
 &=\frac{|\nu(y)\cdot y|^2+2}{|y|^2+4}
 >\frac14,
\end{align*}
as desired. See Figure~\ref{Ffourfans}.

\begin{figure}[htbp]
\centering
\begin{tikzpicture}[scale=1.22,font=\small,line cap=round,line join=round]
  \coordinate (Y) at (.25,-.25);

  \draw[thin] (0,0) circle (2);
  \draw[thin] (0,0) circle (1);

  \foreach \ang in {0,90,180,270}{
    \begin{scope}[rotate=\ang]
      \draw[thin,densely dotted] (2,0) -- (.35,.76);
    \end{scope}
  }
  \foreach \vertex in {(2,0),(-2,0),(0,2)}{
    \draw[thin,dashed] \vertex -- (Y);
  }

  \begin{scope}
    \clip (0,0) circle (1);
    \draw[line width=1pt] (-1.25,-.25)
      .. controls (-.25,-1) and (.75,-.25) .. (1.75,2);
  \end{scope}

  \draw[->,line width=.7pt] (0,-2) -- (.31,.17);
  \node[left,inner sep=2pt] at (.10,-1.30) {$e$};
  \draw[->,line width=.8pt] (Y) -- ++(-.6,.8)
    node[pos=.67,left,inner sep=3pt] {$\nu(y)$};
  \fill (Y) circle (1.2pt) node[below right,inner sep=2pt] {$y$};

  \node at (-.55,-.34) {$Z_w$};
  \node at (.47,.44) {$B_1$};
  \node at (1.18,1.13) {$B_2$};
  \fill (2,0) circle (1pt) node[right] {$2e_1$};
  \fill (-2,0) circle (1pt) node[left] {$-2e_1$};
  \fill (0,2) circle (1pt) node[above] {$2e_2$};
  \fill (0,-2) circle (1pt) node[below] {$-2e_2$};
\end{tikzpicture}
\caption{The four fans at a regular zero $y$. The solid ray from
$z=-2e_2$ has direction $e=(y-z)/|y-z|$ and
$|\nu(y)\cdot e|>1/2$.}
\label{Ffourfans}
\end{figure}
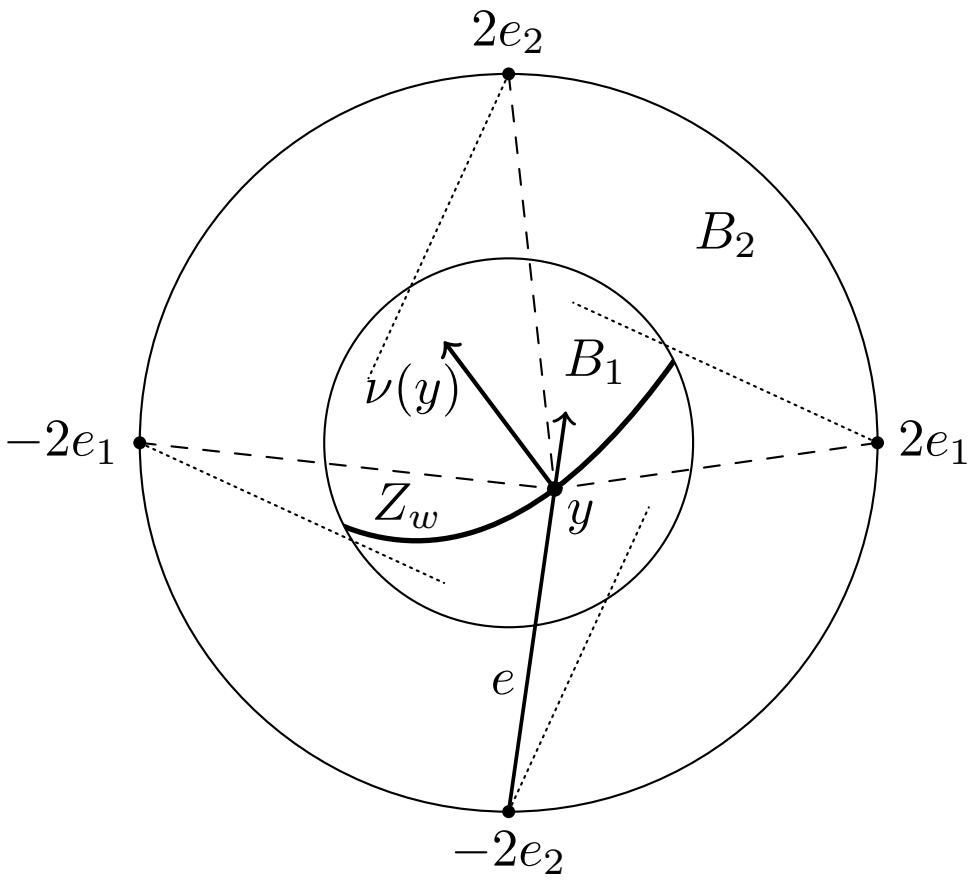

For each $z\in\{\pm2e_1,\pm2e_2\}$, we let the direction
$e\in S^1$ vary and count the regular zeros on the
corresponding rays. More precisely, for each $e\in S^1$,
we define
\begin{align*}
 n_z(e)=\#\left\{y\in B_1:
 w(y)=0,\ \nabla w(y)\ne0,\ \pi_z(y)=e,\
 |\nu(y)\cdot e|\ge\frac12\right\}.
\end{align*}
By the preceding estimate, every regular zero in $B_1$
is counted by at least one of the four families of rays.

We next estimate the length of the nodal set in terms of
the counting functions $n_z$. By the Sobolev embedding,
we have $w\in C^1(B_2)$. Thus, by the implicit function
theorem and second countability, the regular zero set
is countably $1$-rectifiable. Since $\pi_z$ is Lipschitz
on $B_1$, we may apply the area formula to obtain
\begin{align*}
 \int_{S^1}n_z(e)\dd e
 =\int_{Z_w\cap B_1}
 \mathbf{1}_{\{|\nu(y)\cdot\pi_z(y)|\ge1/2\}}
 |D_\tau\pi_z(y)|\dd\HH^1(y),
\end{align*}
where $\tau$ denotes the unit tangent to the regular
zero set. 
To estimate the nodal length, we next obtain a lower
bound for $|D_\tau\pi_z(y)|$ at the counted zeros.
Setting $e=\pi_z(y)$, we have
\begin{align*}
 D_\tau\pi_z(y)
 =D_\tau\left(\frac{y-z}{|y-z|}\right)
 =\frac{\tau}{|y-z|}
 -\frac{(y-z)((y-z)\cdot\tau)}{|y-z|^3}
 =\frac{\tau-(\tau\cdot e)e}{|y-z|}.
\end{align*}
Since $\tau$ and $\nu$ form an orthonormal basis,
we have
\begin{align*}
 |\tau-(\tau\cdot e)e|^2
 =1-|\tau\cdot e|^2
 =|\nu\cdot e|^2.
\end{align*}
Thus, using $1\le |y-z|\le3$, we obtain
\begin{align*}
 |D_\tau\pi_z(y)|
 =\frac{|\nu(y)\cdot\pi_z(y)|}{|y-z|}
 \ge\frac16
\end{align*}
whenever $|\nu(y)\cdot\pi_z(y)|\ge1/2$.
By \eqref{EQL0101}, for every
regular zero $y\in B_1$, at least one of the four
directions satisfies
$|\nu(y)\cdot\pi_z(y)|\ge1/2$. Consequently,
\begin{align*}
 \sum_z
 \mathbf{1}_{\{|\nu(y)\cdot\pi_z(y)|\ge1/2\}}
 |D_\tau\pi_z(y)|\ge\frac16.
\end{align*}
Since $w$ has only finitely many critical points
in $\overline B_1$, by assumption, its singular zeros
have zero $\HH^1$ measure.
Integrating the preceding inequality and applying
the area formula yield
\begin{align}
\label{EQL0102}
\begin{split}
 \HH^1(Z_w\cap B_1)
 &=\int_{Z_w\cap B_1}1\dd\HH^1(y)\\
 &\le6\int_{Z_w\cap B_1}
 \sum_z
 \mathbf{1}_{\{|\nu(y)\cdot\pi_z(y)|\ge1/2\}}
 |D_\tau\pi_z(y)|\dd\HH^1(y)\\
 &=6\sum_z\int_{S^1}n_z(e)\dd e.
 \end{split}
\end{align}

To estimate $n_z(e)$, we first note that, since
$\nabla w\in W^{1,p}_{\rm loc}(B_2)$, Sobolev slicing
in polar coordinates centered at $z$ implies that
\begin{align*}
 t\mapsto\nabla w(z+te)
\end{align*}
is locally absolutely continuous on
$\{t>0:z+te\in B_1\}$ for almost every $e\in S^1$.
Since $w$ has only finitely many critical points
in $\overline B_1$, we may further assume that
$\nabla w(z+te)\ne0$ whenever $z+te\in B_1$.
Consequently,
\begin{align*}
 t\mapsto\nu(z+te)
 =\frac{\nabla w(z+te)}{|\nabla w(z+te)|}
\end{align*}
is also locally absolutely continuous on this interval.

Fix such a direction $e\in S^1$. Suppose first that
$2\le n_z(e)<\infty$, and denote the counted zeros
on the ray by $z+t_i e$, where
 $t_1<t_2<\cdots<t_{n_z(e)}.$
Since $B_1$ is convex, the line segment between
$z+t_i e$ and $z+t_{i+1}e$ lies in $B_1$.
Applying Rolle's theorem to the function
$t\mapsto w(z+te)$ on $[t_i,t_{i+1}]$,
we obtain a point $t_*\in(t_i,t_{i+1})$ such that
\begin{align*}
 e\cdot\nabla w(z+t_*e)=0.
\end{align*}
Since the ray does not meet any critical point in $B_1$,
we have
\begin{align*}
 e\cdot\nu(z+t_*e)=0.
\end{align*}
By the definition of $n_z(e)$ and the fundamental
theorem of calculus, we obtain
\begin{align*}
 1
 &\le |e\cdot\nu(z+t_i e)|
      +|e\cdot\nu(z+t_{i+1}e)|\\
 &\le\int_{t_i}^{t_*}
 \left|\sum_{j,k=1}^2
 e_j e_k\partial_k\nu_j(z+te)\right|\dd t
 +\int_{t_*}^{t_{i+1}}
 \left|\sum_{j,k=1}^2
 e_j e_k\partial_k\nu_j(z+te)\right|\dd t\\
 &=\int_{t_i}^{t_{i+1}}
 \left|\sum_{j,k=1}^2
 e_j e_k\partial_k\nu_j(z+te)\right|\dd t
 \le\int_{t_i}^{t_{i+1}}
 |\nabla\nu(z+te)|\dd t,
\end{align*}
where the last inequality follows from the
Cauchy--Schwarz inequality and $|e|=1$.
Summing over $i=1,\ldots,n_z(e)-1$, we obtain
\begin{align*}
 n_z(e)-1
 &\le\sum_{i=1}^{n_z(e)-1}
 \int_{t_i}^{t_{i+1}}|\nabla\nu(z+te)|\dd t
 =\int_{t_1}^{t_{n_z(e)}}
 |\nabla\nu(z+te)|\dd t\\
 &\le\int_{\{t>0:\,z+te\in B_1\}}
 |\nabla\nu(z+te)|\dd t.
\end{align*}
If $n_z(e)=\infty$, the same argument applies to
any $N$ counted zeros, with $n_z(e)$ replaced by $N$.
Letting $N\to\infty$, and noting that the estimate
is trivial for $n_z(e)\le1$, we conclude that
\begin{align}
\label{EQL0103}
 n_z(e)\le1+\int_{\{t>0:\,z+te\in B_1\}}
 |\nabla\nu(z+te)|\dd t.
\end{align}

Substituting \eqref{EQL0103} into \eqref{EQL0102}
and using the polar coordinate transformation
$y=z+te$, for which $\dd y=t\dd t\dd e$,
we obtain
\begin{align}
\label{EQL0108}
\begin{split}
 \HH^1(Z_w\cap B_1)
 &\le C+C\sum_z\int_{S^1}
 \int_{\{t>0:\,z+te\in B_1\}}
 |\nabla\nu(z+te)|\dd t\dd e\\
 &=C+C\sum_z\int_{B_1}
 \frac{|\nabla\nu(y)|}{|y-z|}\dd y\\
 &\le C\left(1+\int_{B_1}|\nabla\nu(y)|\dd y\right),
 \end{split}
\end{align}
where the last inequality follows from $|y-z|\ge1$.
Although $\nu$ is not defined at the critical points of $w$,
these points form a set of zero Lebesgue measure and hence
can be disregarded in the above integrals.

It remains to construct a function $w$ satisfying
\eqref{EQL0104} with $Z_w=Z_u$ and to estimate
 $\int_{B_1}|\nabla\nu(y)|\dd y.$
Define
\begin{align*}
 \partial=\frac12(\partial_1-i\partial_2)
 \andand
 \bar\partial=\frac12(\partial_1+i\partial_2).
\end{align*}
Away from the critical points of $w$, we have
\begin{align*}
 \nu_1-i\nu_2
 =\frac{2\partial w}{|2\partial w|}
 =e^{i\operatorname{Im}\log(2\partial w)},
\end{align*}
where the logarithm is defined locally. By the chain
rule and the definition of $\bar\partial$, we obtain
\begin{align}
\label{EQL0107}
\begin{split}
 |\nabla\nu|
 &=|\nabla\operatorname{Im}\log(2\partial w)|
 \le 2|\bar\partial\log(2\partial w)|+|\nabla\log|2\partial w||
 \\
 &=\frac{|\Delta w|}{|\nabla w|}+|\nabla\log|\nabla w||.
\end{split}
\end{align}
To control the first term of \eqref{EQL0107}, we seek a function $w$
satisfying
\begin{align}
\label{EQL0106}
 |\Delta w|\le C|\nabla w|.
\end{align}
We construct such a function by setting $w=u/a$,
where $a$ is a positive solution of
\begin{align}
\label{EQL0105}
 \begin{cases}
 \Delta a+Va=0 &\text{in }B_2,\\
 a=1 &\text{on }\partial B_2,
 \end{cases}
\end{align}
where $\norm{V}_{L^\infty(B_2)}\le c$ since
we have rescaled $B(x,2r)$ to $B_2$ using the
smallness assumption on $V$.
We first establish the existence and positivity of $a$.
For $f\in L^\infty(B_2)$, by the Lax-Milgram theorem
and elliptic regularity, there exists a unique solution
$b\in W^{2,p}(B_2)\cap W_0^{1,p}(B_2)$,
$1<p<\infty$, to
\begin{align*}
 \begin{cases}
 -\Delta b=f &\text{in }B_2,\\
 b=0 &\text{on }\partial B_2.
 \end{cases}
\end{align*}
We define
\begin{align*}
 (-\Delta_D)^{-1}f=b.
\end{align*}
Since
\begin{align*}
 (-\Delta_D)^{-1}1=1-\frac{|y|^2}{4},
\end{align*}
by the weak comparison principle, we obtain
\begin{align*}
 |(-\Delta_D)^{-1}f(y)|
 \le\norm{f}_{L^\infty(B_2)}
 \left(1-\frac{|y|^2}{4}\right)
 \le\norm{f}_{L^\infty(B_2)}.
\end{align*}
Consequently, for any $a_1,a_2\in L^\infty(B_2)$,
we have
\begin{align*}
 \norm{(-\Delta_D)^{-1}(Va_1)
 -(-\Delta_D)^{-1}(Va_2)}_{L^\infty(B_2)}
 \le \|V\|_{L^\infty(B_2)}\norm{a_1-a_2}_{L^\infty(B_2)}
 \le c\norm{a_1-a_2}_{L^\infty(B_2)}.
\end{align*}
Taking $c\le1/3$, we conclude that the mapping
\begin{align*}
 a\mapsto1+(-\Delta_D)^{-1}(Va)
\end{align*}
is a contraction on $L^\infty(B_2)$. By the Banach
fixed-point theorem, there exists a unique real-valued
$a\in L^\infty(B_2)$ satisfying
\begin{align*}
 a=1+(-\Delta_D)^{-1}(Va).
\end{align*}
Thus, $a$ solves the Dirichlet problem \eqref{EQL0105}, and
\begin{align*}
 \norm{a-1}_{L^\infty(B_2)}
 \le\norm{V}_{L^\infty(B_2)}\norm{a}_{L^\infty(B_2)}
 \le\norm{V}_{L^\infty(B_2)}
 \left(1+\norm{a-1}_{L^\infty(B_2)}\right).
\end{align*}
It follows that
\begin{align*}
 \norm{a-1}_{L^\infty(B_2)}
 &\le\frac{\norm{V}_{L^\infty(B_2)}}
 {1-\norm{V}_{L^\infty(B_2)}}\le\frac12,
\end{align*}
and hence
\begin{align}
\label{EQL0112}
 \frac12\le a\le\frac32.
\end{align}
Since $-\Delta(a-1)=Va\in L^\infty(B_2)$ and
$a-1=0$ on $\partial B_2$, by elliptic regularity
we have $a\in W^{2,p}(B_2)$ for every $1<p<\infty$.
Moreover, by the Sobolev embedding and the elliptic
$W^{2,4}$ estimate, we obtain
\begin{align}
\label{EQL0113}
 \norm{\nabla a}_{L^\infty(B_2)}
 \le C\norm{a-1}_{W^{2,4}(B_2)}
 \le C\norm{Va}_{L^4(B_2)}
 \le C\norm{V}_{L^\infty(B_2)}
          \norm{a}_{L^\infty(B_2)}
 \le C.
\end{align}
Also $u\in W^{1,2}_{\rm loc}(B_2)\subset L^4_{\rm loc}(B_2)$ and
$\Delta u=-Vu\in L^4_{\rm loc}(B_2)$. Interior regularity and
$1/2\le a\le3/2$ give $u,w=u/a\in W^{2,4}_{\rm loc}(B_2)$. Thus
$Z_w=Z_u$ and
\[
 \Delta w=\frac{\Delta(aw)-w\Delta a-2\nabla a\cdot\nabla w}{a}
         =-2\nabla\log a\cdot\nabla w .
\]
Since $w$ is real-valued, we have
\begin{align*}
 4\bar\partial\partial=\Delta
 \andand
 |2\partial w|=|\nabla w|.
\end{align*}
Thus, wherever $\nabla w\ne0$, we obtain
\begin{align*}
 \left|\frac{\Delta w}{4\partial w}\right|
 =\frac{|\Delta w|}{2|\nabla w|}
 =\frac{|\nabla\log a\cdot\nabla w|}{|\nabla w|}
 \le|\nabla\log a|
 \le C,
\end{align*}
which gives \eqref{EQL0106}.

It remains to estimate the second term of \eqref{EQL0107}.
To use the subharmonicity of the logarithmic modulus
of a holomorphic function, we write, with $\xi$ to be
chosen below,
\begin{align}
\begin{split}
\label{EQL0109}
 |\nabla\log|\nabla w||
 &=|\nabla\log|2\partial w||
 =|\nabla(\operatorname{Re}\xi
           +\log|e^{-\xi}2\partial w|)|\\
 &\le|\nabla\xi|+|\nabla\log|e^{-\xi}2\partial w||.
 \end{split}
\end{align}
We therefore seek a function $\xi$ such that
\begin{align}
\label{EQL0111}
    F:=e^{-\xi}2\partial w
\end{align} is holomorphic and
$\nabla\xi\in L^2(\RR^2)$.
Set the quotient below to zero on $\{\partial w=0\}$, where the drift
equation gives $\Delta w=0$ almost everywhere. Since
$\bar\partial(1/(\pi z))=\delta_0$, let
\begin{align*}
 \xi(z)=\frac1\pi\int_{B_2}
 \frac{\Delta w(\zeta)}{4\partial w(\zeta)}
 \frac{\dd\zeta_1\dd\zeta_2}{z-\zeta}.
\end{align*}
The bound on the quotient gives
\begin{align*}
 |\xi(z)|
 \le C\int_{B_2}\frac{\dd\zeta_1\dd\zeta_2}{|z-\zeta|}
 \le C\left(
 \int_{B(z,1)}\frac{\dd\zeta_1\dd\zeta_2}{|z-\zeta|}
 +|B_2|\right)
 \le C,
\end{align*}
from where
\begin{align}
\label{EQL0115}
 \norm{\xi}_{L^\infty(\RR^2)}\le C.
\end{align}
Moreover, for $g\in C_c^\infty(\RR^2;\mathbb C)$,
by the Plancherel theorem, we have
\begin{align*}
 \norm{\bar\partial g}_{L^2(\RR^2)}^2
 =\frac14\int_{\RR^2}
 |i\eta_1-\eta_2|^2|\widehat g(\eta)|^2\dd\eta
 =\frac14\int_{\RR^2}
 |\eta|^2|\widehat g(\eta)|^2\dd\eta
 =\frac14\norm{\nabla g}_{L^2(\RR^2)}^2.
\end{align*}
Since $|\xi(z)|\le C/|z|$ for $|z|\ge4$,
a standard cutoff and approximation argument
allows us to apply the above identity to $\xi$.
Thus,
\begin{align}
\label{EQL0110}
 \norm{\nabla\xi}_{L^2(\RR^2)}
 =2\norm{\bar\partial\xi}_{L^2(\RR^2)}
 =2\left\|\frac{\Delta w}{4\partial w}
 \right\|_{L^2(B_2)}
 \le C.
\end{align} Translation continuity of the kernel in
local $L^1$ gives continuity of $\xi$. The weak product rule yields
\[
 \bar\partial\bigl(e^{-\xi}2\partial w\bigr)
 =e^{-\xi}\bigl(\tfrac12\Delta w-(2\partial w)\bar\partial\xi\bigr)=0
 \quad\text{in }B_2 .
\]
Thus, $F=e^{-\xi}2\partial w$ is holomorphic by Weyl's lemma. If
$F\equiv0$, then $w$ is constant on $B_2$ and its zero in $B_1$ forces
$u\equiv0$. Since $F\not\equiv0$, by the identity theorem, we get
\begin{align*}
 \#\{z\in\overline B_1:\nabla w(z)=0\}
 =\#\{z\in\overline B_1:F(z)=0\}<\infty,
 \andand
 M_0(1)=\sup_{B_1}|u|>0.
\end{align*}
which verifies \eqref{EQL0104} and the second inequality follows since
$u|_{B_1}\equiv0$ would imply $F|_{B_1}\equiv0$.

For every subharmonic function $v$ on $B_{3/2}$ with finite supremum
and $v\not\equiv-\infty$, we have
\begin{align*}
 \|\nabla v\|_{L^1(B_1)}
 \lec\sup_{B_{3/2}}v-\sup_{B_1}v.
\end{align*}
Otherwise, by normalization and the maximum principle, there
exists a sequence of subharmonic functions $v_j$ satisfying
\begin{align*}
 \sup_{B_{3/2}}v_j=0
 \andand
 \sup_{B_1}v_j=-1
 \andand
 \|\nabla v_j\|_{L^1(B_1)}\to\infty.
\end{align*}
By \cite[Theorems~3.2.12--3.2.13]{Hormander}, after passing
to a subsequence,
\begin{align*}
 v_j\to v\quad\text{in }L^1_{\rm loc}(B_{3/2})
 \andand
 \nabla v_j\to\nabla v\quad\text{in }L^1(B_1),
\end{align*}
contradicting $\|\nabla v_j\|_{L^1(B_1)}\to\infty$.
Since $\log|F|$ is subharmonic, we obtain
\begin{align}
 \|\nabla\log|F|\|_{L^1(B_1)}
 \lec\log\frac{\sup_{B_{3/2}}|F|}{\sup_{B_1}|F|}.
 \label{EQ04}
\end{align}
If $\sup_{B_{3/2}}|F|=\sup_{B_1}|F|$, then \eqref{EQ04}
holds by the maximum modulus principle.

Combining \eqref{EQL0108}, \eqref{EQL0107},
\eqref{EQL0106}, \eqref{EQL0109}, \eqref{EQL0110},
and \eqref{EQ04}, we obtain
\begin{align}
\label{EQL0114}
 \HH^1(Z_u\cap B_1)
 \le C\left(1+\|\nabla\log|F|\|_{L^1(B_1)}\right)
 \le C\left(1+
 \log\frac{\sup_{B_{3/2}}|F|}{\sup_{B_1}|F|}\right).
\end{align}
It remains to bound the logarithmic growth of $F$
in terms of that of $u$.
Since $w(y_0)=0$ for some $y_0\in B_1$, according to \eqref{EQL0112} and \eqref{EQL0115}, we have
\begin{align*}
 |u(y)|
 =a(y)|w(y)-w(y_0)|
 \le\frac32|y-y_0|\sup_{B_1}|\nabla w|
 \le C\sup_{B_1}|F|
\end{align*}
for every $y\in B_1$. On the other hand, by \eqref{EQL0112}, \eqref{EQL0113},
and \eqref{EQL0115},
we obtain
\begin{align*}
 |F|
 =e^{-\operatorname{Re}\xi}
 \left|\frac{\nabla u}{a}
 -\frac{u\nabla a}{a^2}\right|
 \le C(|\nabla u|+|u|).
\end{align*}
Thus, by the interior elliptic estimate,
\begin{align*}
 \frac{\sup_{B_{3/2}}|F|}{\sup_{B_1}|F|}
 &\le C\frac{\norm{\nabla u}_{L^\infty(B_{3/2})}
 +M_0(2)}{M_0(1)}
 \le C\frac{M_0(2)}{M_0(1)}.
\end{align*}
Combining this with \eqref{EQL0114}, we obtain
\begin{align*}
 \HH^1(Z_u\cap B_1)
 \le C\left(1+\log\frac{M_0(2)}{M_0(1)}\right).
\end{align*}
Rescaling proves \eqref{EQ03}.
\end{proof}
The estimate \eqref{EQ03} reduces the problem of
bounding the nodal length to that of controlling
the mean logarithmic growth on small disks.

\section{A slope estimate under a gradient constraint}\label{Supper}

\subsection{A gradient constraint and its consequences}\label{Sstatements}
The estimate needed for \eqref{EQ02} concerns the increase of the
supremum of a function as a ball expands. For $v(x)>-\infty$,
\begin{align*}
 \sup_{B(x,2s)}v-\sup_{B(x,s)}v
 \le \sup_{B(x,2s)}v-v(x)
 \le 2s\sup_{y\in B(x,2s)\setminus\{x\}}
          \left(\frac{v(y)-v(x)}{|y-x|}\right)_+ .
\end{align*}
We estimate this one-sided slope in $\R^n$ for $n\ge2$.
Throughout the proof of the slope estimate, 
\[p_*=\frac{n}{n-1}\] and
$C$ denotes a constant depending only on $n$ unless otherwise indicated.
We write $X\lec_n Y$ if $X\le C Y$ and $X\sim_n Y$ if both
$X\lec_n Y$ and $Y\lec_n X$.
An upper test of $v$ at a finite point $x$ is a $C^2$ function $P$
defined near $x$ such that $P(x)=v(x)$ and $P\ge v$ near $x$.

\begin{theorem}\label{A2TH01}
Let $v:B_4\to[-\infty,\infty)$ be upper semicontinuous with
$\sup_{B_4}v<\infty$ and $\sup_{B_1}v>-\infty$. Suppose that
for some $L\ge0$, every upper test $P$ of $v$ at a finite point $x$
satisfies
\begin{align}
 |\nabla P(x)|>L\quad\Longrightarrow\quad \Delta P(x)\ge0.
 \label{A2EQ01}
\end{align}
For $z\in B_3$, set $S_v(z)=+\infty$ if $v(z)=-\infty$ and otherwise set
\begin{align}
 S_v(z)=\sup_{\substack{x\in B_3\\x\ne z}}
           \frac{v(x)-v(z)}{|x-z|}.
 \label{A2EQcone}
\end{align}
Then
\begin{align}
 |\{z\in B_2:S_v(z)>\lambda\}|
 \lec_n\left(\frac{L+\sup_{B_4}v-\sup_{B_1}v}{\lambda}\right)^{p_*},
 \qquad \lambda>0.
 \label{A2EQendpoint}
\end{align}
\end{theorem}

\begin{corollary}\label{A2C01}
Under the assumptions of Theorem~\ref{A2TH01}, the supremum of $v$
on each ball compactly contained in $B_4$ is finite. Set
\begin{align}
 d_v(x,r)=\frac{\sup_{B(x,r)}v-\sup_{B(x,r/2)}v}{r}.
 \label{A2EQd}
\end{align}
For $1\le p<p_*$,
\begin{align}
 \left\|\sup_{0<r\le1/2}d_v(x,r)\right\|_{L^p_x(B_2)}
 \le\|(S_v)_+\|_{L^p(B_2)}
 \lec_{n,p} L+\sup_{B_4}v-\sup_{B_1}v.
 \label{A2EQmax}
\end{align}
In particular, for $0<s\le1/4$,
\begin{align}
 \left\|\sup_{B(x,2s)}v-\sup_{B(x,s)}v\right\|_{L^p_x(B_2)}
 \lec_{n,p} s\left(L+\sup_{B_4}v-\sup_{B_1}v\right).
 \label{A2EQ02}
\end{align}
\end{corollary}

\begin{corollary}\label{A2C02}
Under the assumptions of Theorem~\ref{A2TH01}, $v$ is finite almost
everywhere and represents an element of $W^{1,p}_{\rm loc}(B_4)$
for $1\le p<p_*$. Moreover,
\begin{align}
 \|\nabla v\|_{L^p(B_2)}
 \lec_{n,p} L+\sup_{B_4}v-\sup_{B_1}v
 \label{E:stronggrad}
\end{align}
and
\begin{align}
 |\{x\in B_2:|\nabla v(x)|>\lambda\}|
 \lec_n\left(\frac{L+\sup_{B_4}v-\sup_{B_1}v}{\lambda}\right)^{p_*},
 \qquad \lambda>0.
 \label{A2EQ03}
\end{align}
\end{corollary}

\begin{remark}
Condition \eqref{A2EQ01} is the viscosity subsolution inequality for
\begin{align*}
 \min\{-\Delta v,|\nabla v|-L\}=0
\end{align*}
at finite values of $v$. Imbert and Silvestre~\cite{IS} proved
H\"older and Harnack estimates for elliptic equations that hold
where the gradient is large. For $L>0$, the function $v/L$ is a
subsolution at finite points of the equation studied by Chang-Lara
and Pimentel~\cite[Section~2]{CLP} at their parameter $r=0$. The one-sided
condition here also admits functions with singularities, such as
$v(x)=\log|x|$ in the plane.
\end{remark}

\begin{remark}\label{R:sharp}
Consider the functions
\begin{align*}
 v(x)=\begin{cases}
 \log|x|,&n=2,\\
 -|x|^{2-n},&n\ge3,
 \end{cases}
 \qquad v(0)=-\infty.
\end{align*}
They satisfy \eqref{A2EQ01} with $L=0$. Since
$|\nabla v(x)|\sim_n|x|^{1-n}$, for all sufficiently large $\lambda$
we have
\begin{align*}
 |\{x\in B_1:|\nabla v(x)|>\lambda\}|\sim_n\lambda^{-p_*}.
\end{align*}
At every $x\ne0$ in $B_1$, taking a directional limit in
\eqref{A2EQcone} gives $S_v(x)\ge|\nabla v(x)|$. Thus the weak
exponent in \eqref{A2EQendpoint} and \eqref{A2EQ03} is optimal,
and the layer-cake formula gives $\nabla v\notin L^{p_*}(B_1)$.

Since $\sup_{B(x,t)}v=v((|x|+t)e_1)$, the increment in
\eqref{A2EQ02} is bounded below by $c_ns|x|^{1-n}$ for
$s\le|x|\le1$. Hence
\begin{align*}
 \int_{B_1}\left(\sup_{B(x,2s)}v-\sup_{B(x,s)}v\right)^{p_*}\dd x
 \gec_n s^{p_*}\int_s^1\frac{\dd r}{r}
 =s^{p_*}\log(1/s),\qquad 0<s\le1/4.
\end{align*}
Consequently neither \eqref{A2EQ02} nor \eqref{A2EQmax} extends
to $p=p_*$.
\end{remark}

The proof of \eqref{A2EQendpoint} has two steps. In Section~\ref{Asec2}
the area formula relates the measure of a family of upper tests
to the measure of their contact points, with a factor of $p_*$.
In Section~\ref{Asec3} we localize the contact points so that
both measures can be estimated using a single distribution function.

\subsection{The measure of the contact set}\label{Asec2}

To exploit \eqref{A2EQ01}, we choose a family of contact functions
whose gradient has prescribed magnitude and whose second derivative
vanishes in the gradient direction.

For $z\in B_3$ and $\lambda>0$, consider a function of the form
$\lambda|y-z|+c$. Choosing the smallest $c$ for which this function
lies above $v$ on $\overline B_3$, we obtain
\begin{align}
 P^v_{z,\lambda}(y)
 =\lambda|y-z|+\max_{x\in\overline B_3}
 \big(v(x)-\lambda|x-z|\big).
 \label{E:contact}
\end{align}
We call $x\in\overline B_3$ a contact point of
$P^v_{z,\lambda}$ if $P^v_{z,\lambda}(x)=v(x)$, or,
equivalently, by \eqref{E:contact},
\begin{align}
 v(x)-\lambda|x-z|
 =\max_{y\in\overline B_3}
 \big(v(y)-\lambda|y-z|\big).
 \label{E:contactmax}
\end{align}
By \eqref{A2EQcone}, if $\lambda<S_v(z)$, then
\begin{align*}
 P^v_{z,\lambda}(z)
 =\max_{x\in\overline B_3}
 \big(v(x)-\lambda|x-z|\big)>v(z).
\end{align*}
Thus the vertex $z$, the only nonsmooth point of $P^v_{z,\lambda}$,
is not a contact point, allowing us to apply the viscosity
condition \eqref{A2EQ01} at any contact point in $B_3$.
For $x\ne z$, writing $e=(x-z)/|x-z|$, we have
\begin{align}
 \nabla P^v_{z,\lambda}(x)=\lambda e
 \andand
 D^2P^v_{z,\lambda}(x)
 =\frac{\lambda}{|x-z|}(I-e\otimes e).
 \label{E:testderivatives}
\end{align}
In particular,
\begin{align*}
 |\nabla P^v_{z,\lambda}(x)|=\lambda
 \andand
 D^2P^v_{z,\lambda}(x)e=0.
\end{align*}
The graph of $P^v_{z,\lambda}$ is a cone with slope $\lambda$
and vertex over $z$. We parametrize these functions by
$(z,\log\lambda)$.
For any upper semicontinuous function $w\not\equiv-\infty$
on $\overline B_3$, define $P^w_{z,\lambda}$ by
\eqref{E:contact} with $v$ replaced by $w$.
For $K\subset B_3\times\R$, set
\begin{align*}
 \Gamma_K(w)=
 \{x\in\overline B_3:
 P^w_{z,\lambda}(x)=w(x)
 \text{ for some }(z,\log\lambda)\in K\}.
\end{align*}
The next lemma compares the $(n+1)$-dimensional measure of $K$
with the $n$-dimensional measure of $\Gamma_K(v)$ under an
interior contact assumption verified in Section~\ref{Asec3}.

\begin{lemma}\label{L:cone}
Let $v$ be as in Theorem~\ref{A2TH01} and let
$K\subset B_3\times\R$ be compact. Suppose that for every
$(z,\log\lambda)\in K$,
\begin{align*}
 L<\lambda<S_v(z),
\end{align*}
and all contact points of $P^v_{z,\lambda}$ lie in $B_3$.
Then
\begin{align}
 p_*|K|\le|\Gamma_K(v)|.
 \label{E:measure}
\end{align}
Moreover, for a.e. $x\in\Gamma_K(v)$, we have
\begin{align}
 S_v(x)=\lambda
 \label{E:contactslope}
\end{align}
for every contact function $P^v_{z,\lambda}$ in the family
touching $v$ at $x$.
\end{lemma}

\begin{proof}
Assume $K\ne\varnothing$.
By \eqref{E:contact} and the triangle inequality,
\begin{align*}
 &\sup_{x\in\overline B_3}
 |P^v_{z,\lambda}(x)-P^v_{z',\lambda'}(x)|
 \le2\sup_{y\in\overline B_3}
 \big|\lambda|y-z|-\lambda'|y-z'|\big|
 \le2\lambda|z-z'|+12|\lambda-\lambda'|.
\end{align*}
Thus $P^v_{z,\lambda}$ depends continuously on $(z,\lambda)$
in $C(\overline B_3)$.
Let $(z_j,\log\lambda_j,x_j)$ be a sequence of contact
triples converging to $(z,\log\lambda,x)$ in
$K\times\overline B_3$. By the above continuity and the
upper semicontinuity of $v$,
\begin{align*}
 P^v_{z,\lambda}(x)
 &=\lim_{j\to\infty}P^v_{z_j,\lambda_j}(x_j)
 =\lim_{j\to\infty}v(x_j)
 \le v(x)\le P^v_{z,\lambda}(x).
\end{align*}
Hence $P^v_{z,\lambda}(x)=v(x)$, and the set of contact
triples is closed in $K\times\overline B_3$ and therefore
compact. Consequently, its projection $\Gamma_K(v)$
onto the $x$-space is also compact.
Since all contact points lie in $B_3$ and $\lambda<S_v(z)$
excludes $z$ as a contact point, we obtain by compactness
\begin{align*}
 \Gamma_K(v)\Subset B_3
 \andand
 \inf_{\substack{(z,\log\lambda)\in K,\ x\in\overline B_3\\
                 P^v_{z,\lambda}(x)=v(x)}}
 |x-z|>0.
\end{align*}

\emph{Semiconvex approximation.}
Fix an open neighborhood $U\Subset B_3$ of $\Gamma_K(v)$.
Since $v$ is only upper semicontinuous, we first regularize
$v$ to obtain the differentiability needed for the area
formula. Our goal is to prove \eqref{E:measure} with $v$
replaced by a semiconvex function $u$ satisfying
\begin{align}
\label{Goal1}
 \Gamma_K(u)\subset U
 \andand
 \Delta u\ge0\quad\text{a.e. on }\Gamma_K(u).
\end{align}
For $\varepsilon>0$, define
\begin{align*}
 u_\varepsilon(x)=\max_{y\in\overline B_3}
 \left(v(y)-\frac{|x-y|^2}{2\varepsilon}\right),
 \qquad x\in\R^n.
\end{align*}
By expanding the quadratic term,
\begin{align}
 u_\varepsilon(x)+\frac{|x|^2}{2\varepsilon}
 =\max_{y\in\overline B_3}
 \left(v(y)+\frac{x\cdot y}{\varepsilon}
 -\frac{|y|^2}{2\varepsilon}\right).
 \label{E:semiconvex}
\end{align}
Since the right-hand side of \eqref{E:semiconvex} is
the supremum of affine functions, $u_\varepsilon$ is
semiconvex.

To ensure that $\Gamma_K(u_\varepsilon)\subset U$, we study
the limiting behavior of the contact points of $u_\varepsilon$
as $\varepsilon\to0$.
For $(z,\log\lambda)\in K$, let $\tilde x$
be a contact point of $P^{u_\varepsilon}_{z,\lambda}$ and
choose $\tilde y\in\overline B_3$ such that
\begin{align*}
 u_\varepsilon(\tilde x)
 =v(\tilde y)-\frac{|\tilde x-\tilde y|^2}{2\varepsilon}.
\end{align*}
Since $u_\varepsilon\ge v$ on $\overline B_3$, by
\eqref{E:contact}, we have
$P^{u_\varepsilon}_{z,\lambda}\ge P^v_{z,\lambda}$.
By the contact condition and the triangle inequality,
\begin{align}
\begin{split}
 0
 &\le P^v_{z,\lambda}(\tilde y)-v(\tilde y)
 \le P^{u_\varepsilon}_{z,\lambda}(\tilde y)-v(\tilde y)\\
 &=P^{u_\varepsilon}_{z,\lambda}(\tilde x)-v(\tilde y)
   +\lambda(|\tilde y-z|-|\tilde x-z|)
 =u_\varepsilon(\tilde x)-v(\tilde y)
   +\lambda(|\tilde y-z|-|\tilde x-z|)\\
 &\le\lambda|\tilde x-\tilde y|
   -\frac{|\tilde x-\tilde y|^2}{2\varepsilon}
 =\frac{\varepsilon\lambda^2}{2}
   -\frac{(|\tilde x-\tilde y|-\varepsilon\lambda)^2}
         {2\varepsilon}
 \le\frac{\varepsilon\lambda^2}{2}.
\end{split}
\label{E:shift}
\end{align}
In particular, \eqref{E:shift} implies
\begin{align}
 |\tilde x-\tilde y|\le2\varepsilon\lambda
 \andand
 0\le P^v_{z,\lambda}(\tilde y)-v(\tilde y)
 \le\frac{\varepsilon\lambda^2}{2}.
 \label{E:shift1}
\end{align}
We claim that, for sufficiently small $\varepsilon$,
\begin{align}
 \tilde x,\tilde y\in U
 \andand
 |\tilde x-z|\ge c>0
 \label{E:contactlocalization}
\end{align}
uniformly over all the above choices.
Otherwise, there exist sequences $\varepsilon_j\to0$,
$(z_j,\log\lambda_j)\in K$, and corresponding points
$\tilde x_j,\tilde y_j$ such that, after passing to a subsequence,
\begin{align*}
 \tilde x_j\notin U,\quad\text{or}\quad
 \tilde y_j\notin U,\quad
 \text{or}\quad
 |\tilde x_j-z_j|\to0.
\end{align*}
By compactness of $K\times\overline B_3\times\overline B_3$,
after passing to a subsequence, we have
\begin{align*}
 (z_j,\log\lambda_j)\to(z_0,\log\lambda_0)
 \andand
 \tilde x_j\to x_0
 \andand
 \tilde y_j\to y_0.
\end{align*}
By \eqref{E:shift1} and the boundedness of $\lambda_j$,
we have $x_0=y_0$.
By \eqref{E:shift1}, the continuity of the contact functions,
and the upper semicontinuity of $v$,
\begin{align*}
 P^v_{z_0,\lambda_0}(y_0)
 &=\lim_{j\to\infty}P^v_{z_j,\lambda_j}(\tilde y_j)
 =\lim_{j\to\infty}v(\tilde y_j)
 \le v(y_0)
 \le P^v_{z_0,\lambda_0}(y_0).
\end{align*}
Thus $y_0\in\Gamma_K(v)\subset U$, and consequently
\begin{align}
\label{contra1}
 \lim_{j\to\infty}\tilde{x}_j
 =\lim_{j\to\infty}\tilde{y}_j=x_0=y_0\in U.
\end{align}
Since $(z_0,\log\lambda_0)\in K$, the assumption
$\lambda_0<S_v(z_0)$ excludes $z_0$ as a contact point.
Consequently,
\begin{align}
\label{contra2}
 |x_0-z_0|>0.
\end{align}
Combining \eqref{contra1} and \eqref{contra2}, we obtain a
contradiction, which proves \eqref{E:contactlocalization}.
In particular, for sufficiently small $\varepsilon$, we have
\begin{align}
 \Gamma_K(u_\varepsilon)\subset U.
 \label{E:contactinclusion}
\end{align}

Fix such an $\varepsilon$ and write $u=u_\varepsilon$.
By the compactness argument at the beginning of the proof
and \eqref{E:contactinclusion}, we have
$\Gamma_K(u)\Subset B_3$.
For each $(z,\log\lambda)\in K$, let $x$ be any contact
point of $P^u_{z,\lambda}$ and let $y$ be any maximizer
in the definition of $u(x)$.
To verify the second condition in \eqref{Goal1}, we use
classical differentiability results for semiconvex functions
together with the viscosity condition \eqref{A2EQ01}.

Since $u$ is semiconvex and $P^u_{z,\lambda}$ is smooth
near each contact point $x$ by
\eqref{E:contactlocalization}, $u$ is differentiable at
every contact point \cite[Lemma~1.2]{HarveyLawson}.
Moreover, by Alexandrov's theorem and
\eqref{E:testderivatives},
\begin{align}
 \nabla u(x)=\lambda e
 \andand
 D^2u(x)\le\frac{\lambda}{|x-z|}(I-e\otimes e),
 \label{E:coneupper}
\end{align}
where $e=(x-z)/|x-z|$ and the second inequality holds
in the sense of quadratic forms at a.e. contact point.

At a contact point $x$ where $u$ is twice differentiable
in the sense of Alexandrov, since $y\in B_3$ by
\eqref{E:contactlocalization}, the definition of $u$ gives,
for sufficiently small $h$,
\begin{align*}
 u(x+h)
 &\ge v(y+h)-\frac{|x+h-(y+h)|^2}{2\varepsilon}
 =v(y+h)-\frac{|x-y|^2}{2\varepsilon}.
\end{align*}
Thus, by the second-order Taylor expansion of $u$,
\begin{align*}
 v(y+h)
 &\le u(x+h)+\frac{|x-y|^2}{2\varepsilon}\\
 &=u(x)+\frac{|x-y|^2}{2\varepsilon}
   +\nabla u(x)\cdot h
   +\frac12h^TD^2u(x)h+o(|h|^2)\\
 &=v(y)+\nabla u(x)\cdot h
   +\frac12h^TD^2u(x)h+o(|h|^2).
\end{align*}
For any $\eta>0$, the quadratic polynomial
\begin{align*}
 Q(y+h)=v(y)+\nabla u(x)\cdot h
 +\frac12h^TD^2u(x)h+\eta|h|^2
\end{align*}
touches $v$ from above at $y$ for sufficiently small $h$.
By \eqref{E:coneupper} and the assumption on $\lambda$,
\begin{align*}
 |\nabla Q(y)|=|\nabla u(x)|=\lambda>L.
\end{align*}
Thus, by \eqref{A2EQ01},
\begin{align*}
 0\le\Delta Q(y)=\Delta u(x)+2n\eta.
\end{align*}
Letting $\eta\to0$, we obtain
\begin{align}
 \Delta u(x)\ge0
 \qquad\text{for a.e. }x\in\Gamma_K(u).
 \label{E:contactlap}
\end{align}

\emph{The measure estimate.}
We now prove
\begin{align*}
 p_*|K|\le|\Gamma_K(u)|
\end{align*}
using the area formula and the differential properties
of $u$ established above.

To apply the area formula, we first show that $\nabla u$
is Lipschitz on $\Gamma_K(u)$.
At every contact point $x$ of $P^u_{z,\lambda}$, by the
contact condition, the concavity of the square root,
and \eqref{E:coneupper}, we have
\begin{align}
\begin{split}
\label{cov1}
 u(x+h)-u(x)
 &\le P^u_{z,\lambda}(x+h)-P^u_{z,\lambda}(x)
 =\lambda(|x+h-z|-|x-z|)\\
 &\le\lambda\frac{|x+h-z|^2-|x-z|^2}{2|x-z|}
 =\nabla u(x)\cdot h+\frac{\lambda}{2|x-z|}|h|^2,
 \end{split}
\end{align}
where $x+h\in B_3$.
By compactness of $K$ and \eqref{E:contactlocalization}, we obtain
\begin{align}
\label{cov2}
 \frac{\lambda}{2|x-z|}
 \le\frac{1}{2c}\sup_{(z,\log\lambda)\in K}\lambda<\infty.
\end{align}
To apply the Lipschitz derivative criterion in
\cite[Proposition~4.11.3]{Fathi}, we also need a quadratic
lower bound. By \eqref{E:semiconvex} and differentiability
of $u$ at the contact points,
\begin{align*}
 u(x+h)+\frac{|x+h|^2}{2\varepsilon}
 &\ge u(x)+\frac{|x|^2}{2\varepsilon}
 +\left(\nabla u(x)+\frac{x}{\varepsilon}\right)\cdot h,
\end{align*}
which yields
\begin{align}
\label{cov3}
 u(x+h)-u(x)-\nabla u(x)\cdot h
 \ge-\frac{|h|^2}{2\varepsilon}.
\end{align}
Combining \eqref{cov3} with \eqref{cov1} and \eqref{cov2}, we obtain
\begin{align}
 |u(x+h)-u(x)-\nabla u(x)\cdot h|\le C|h|^2
 \label{convex1}
\end{align}
for all $x\in\Gamma_K(u)$ and $x+h\in B_3$, where $C$ here
may depend on $K$, $c$, and $\varepsilon$.
By \eqref{convex1} and \cite[Proposition~4.11.3]{Fathi},
after rescaling to the unit ball, we have
\begin{align*}
 |\nabla u(x_1)-\nabla u(x_2)|\le6C|x_1-x_2|
\end{align*}
for all $x_1,x_2\in\Gamma_K(u)$ satisfying
\begin{align*}
 |x_1-x_2|<\operatorname{dist}(\Gamma_K(u),\partial B_3).
\end{align*}
Since $\Gamma_K(u)\Subset B_3$ and $\nabla u$ is bounded
on $\Gamma_K(u)$ by \eqref{E:coneupper}, we conclude
that $\nabla u$ is Lipschitz on $\Gamma_K(u)$.

To estimate $|K|$ using the area formula, we construct a map
whose image covers $K$.
For every $(z,\log\lambda)\in K$ and each corresponding
contact point $x$, the first identity in \eqref{E:coneupper}
gives
\begin{align*}
 z=x-\frac{|x-z|}{\lambda}\nabla u(x)
 \andand
 \lambda=|\nabla u(x)|.
\end{align*}
Setting $\sigma=|x-z|/\lambda$, we thus define the map
\begin{align}
 \Phi(x,\sigma)
 =\big(x-\sigma\nabla u(x),\log|\nabla u(x)|\big),
 \label{E:map}
\end{align}
for $x\in\Gamma_K(u)$ and $\sigma>0$.
Let
\begin{align*}
 \mathcal C
 =\left\{\left(x,\frac{|x-z|}{\lambda}\right):
 (z,\log\lambda)\in K,\ 
 x\text{ is a contact point of }P^u_{z,\lambda}\right\}.
\end{align*}
By construction, $\Phi(\mathcal C)=K$.
On the other hand, the second inequality in
\eqref{E:coneupper} gives
\begin{align*}
 \sigma D^2u(x)\le I-e\otimes e
 \andand
 e=\frac{\nabla u(x)}{|\nabla u(x)|}
\end{align*}
for a.e. $x\in\Gamma_K(u)$ and every $(x,\sigma)\in\mathcal C$.
Consequently, defining
\begin{align*}
 I_x=\{\sigma>0:\sigma D^2u(x)\le I-e\otimes e\},
\end{align*}
we have
\begin{align*}
 \{\sigma:(x,\sigma)\in\mathcal C\}\subset I_x
\end{align*}
for a.e. $x\in\Gamma_K(u)$.
In view of the area formula and Fubini's theorem, our next
goal is to prove
\begin{align*}
 \int_{I_x}|\det D\Phi(x,\sigma)|\dd\sigma
 \le\frac1{p_*}
\end{align*}
for a.e. $x\in\Gamma_K(u)$.

To compute the Jacobian of $\Phi$, we use
\cite[Theorems~2.3 and~2.8]{Rockafellar} for the convex
function $u+|\cdot|^2/(2\varepsilon)$, obtaining
\begin{align*}
 \nabla u(x+h)-\nabla u(x)=D^2u(x)h+o(|h|)
\end{align*}
for a.e. $x\in\Gamma_K(u)$ as $h\to0$ with
$x+h\in\Gamma_K(u)$.
Since $\Gamma_K(u)$ is compact, we may use the differential
on Borel sets as in \cite[Definition~4.2]{DeLellis}.
Thus, differentiating \eqref{E:map} relative to
$\Gamma_K(u)\times(0,\infty)$, we obtain
\begin{align*}
 D\Phi(x,\sigma)=
 \begin{pmatrix}
 I-\sigma D^2u(x)&-\nabla u(x)\\
 |\nabla u(x)|^{-1}e^TD^2u(x)&0
 \end{pmatrix}
\end{align*}
for a.e. $x\in\Gamma_K(u)$ and every $\sigma>0$.

In an orthonormal basis $e,e_2,\ldots,e_n$, expanding
along the last column gives, for $\sigma\in I_x$,
\begin{align*}
 |\det D\Phi|
 =\frac1{\sigma}\det(I-e\otimes e-\sigma D^2u(x)).
\end{align*}
Since $\sigma\in I_x$, the matrix
$I-e\otimes e-\sigma D^2u(x)$ is positive semidefinite.
The first diagonal entry in this basis is $\sigma \alpha$, where
$\alpha=-e^TD^2u(x)e\ge0$. The remaining diagonal entries satisfy
\begin{align*}
 0\le\sum_{i=2}^n(1-\sigma e_i^TD^2u(x)e_i)
 =n-1-\sigma(\Delta u(x)+\alpha)\le n-1-\sigma \alpha.
\end{align*}
By Hadamard's inequality, the arithmetic--geometric mean
inequality, and \eqref{E:contactlap},
\begin{align*}
 |\det D\Phi|
 &\le \alpha\prod_{i=2}^n
       (1-\sigma e_i^TD^2u(x)e_i)\\
 &\le \alpha\left(1-\frac{\sigma(\Delta u(x)+\alpha)}{n-1}\right)^{n-1}\\
 &\le \alpha\left(1-\frac{\sigma \alpha}{n-1}\right)^{n-1}.
\end{align*}
If $\alpha=0$, the determinant vanishes. Otherwise,
$\sigma \alpha\le n-1$, and hence
\begin{align}
\begin{split}
 \int_{I_x}|\det D\Phi(x,\sigma)|\dd\sigma
 &\le\int_0^{(n-1)/\alpha}
 \alpha\left(1-\frac{\sigma \alpha}{n-1}\right)^{n-1}\dd\sigma\\
 &=\frac{n-1}{n}=\frac1{p_*}.
\end{split}
\label{E:jac}
\end{align}

By compactness of $K$ and \eqref{E:coneupper},
$|\nabla u|$ is bounded away from zero on $\Gamma_K(u)$.
Thus $\Phi$ is Lipschitz on $\Gamma_K(u)$ times any bounded
interval of $\sigma$.
Moreover, $\mathcal C$ is compact, being the continuous
image of the compact set of contact triples of $u$.
Since $\Phi(\mathcal C)=K$, by the area formula
\cite[Proposition~4.3]{DeLellis}, Fubini's theorem,
and \eqref{E:jac}, we obtain
\begin{align*}
 |K|
 &=|\Phi(\mathcal C)|
 \le\int_{\mathcal C}|\det D\Phi(x,\sigma)|
 \dd x\dd\sigma\\
 &\le\int_{\Gamma_K(u)}\int_{I_x}
 |\det D\Phi(x,\sigma)|\dd\sigma\dd x
 \le\frac{|\Gamma_K(u)|}{p_*}
 \le\frac{|U|}{p_*}.
\end{align*}
Taking the infimum over $U$ proves \eqref{E:measure}.

\emph{The slope at contact points.}
It remains to prove \eqref{E:contactslope}.
At every contact point $x$, by the contact condition and
the triangle inequality, we have
\begin{align*}
 v(y)-v(x)
 \le P^v_{z,\lambda}(y)-P^v_{z,\lambda}(x)
 =\lambda(|y-z|-|x-z|)
 \le\lambda|y-x|,\qquad y\in B_3.
\end{align*}
Thus $S_v(x)\le\lambda$.
For the reverse inequality, consider
\begin{align*}
 g=\inf_{(z,\log\lambda)\in K}P^v_{z,\lambda}.
\end{align*}
By compactness of $K$, the Lipschitz constants of
$P^v_{z,\lambda}$ are uniformly bounded with respect to
$(z,\log\lambda)\in K$. Hence $g$ is Lipschitz.
By construction, $g\ge v$ on $\overline B_3$ and
$g=v$ on $\Gamma_K(v)$.
By Rademacher's theorem and the Lebesgue density theorem,
for a.e. $x\in\Gamma_K(v)$, $g$ is differentiable at $x$
and $x$ is a density point of $\Gamma_K(v)$.
Fix such an $x$ and let $(z,\log\lambda)\in K$ satisfy
$P^v_{z,\lambda}(x)=v(x)$.
Since $g\le P^v_{z,\lambda}$ on $\overline B_3$ and
$g(x)=v(x)=P^v_{z,\lambda}(x)$,
by the first derivative test and \eqref{E:testderivatives},
\begin{align*}
 \nabla g(x)=\nabla P^v_{z,\lambda}(x)
 =\lambda\frac{x-z}{|x-z|}.
\end{align*}
Since $x$ is a density point of $\Gamma_K(v)$,
we may approach $x$ within $\Gamma_K(v)$ in directions
tending to $(x-z)/|x-z|$. Consequently,
\begin{align*}
 S_v(x)
 \ge\limsup_{\substack{y\to x\\
                       y\in\Gamma_K(v)\setminus\{x\}}}
 \frac{g(y)-g(x)}{|y-x|}
 =|\nabla g(x)|=\lambda.
\end{align*}
This proves \eqref{E:contactslope} and completes the proof.
\end{proof}

\subsection{Localization and the distribution of slopes}\label{Asec3}
The function $S_v$ is lower semicontinuous. Indeed, for $s\in\R$,
\begin{align*}
 \{z\in B_3:S_v(z)>s\}
 =\left\{z\in B_3:
 \sup_{y\in B_3}(v(y)-s|y-z|)>v(z)\right\},
\end{align*}
and the supremum on the right is Lipschitz in $z$.

To see how to use Lemma~\ref{L:cone}, let $t>L$. By Tonelli's theorem,
\begin{align*}
 |\{(z,\log\lambda):z\in B_{5/2},\ t<\lambda<S_v(z)\}|
 =\int_t^\infty |\{z\in B_{5/2}:S_v(z)>s\}|\frac{\dd s}{s}.
\end{align*}
For each compact subset $K$ of this parameter set whose contact
points are interior, \eqref{E:measure} and \eqref{E:contactslope} give
\begin{align}
 p_*|K|\le|\Gamma_K(v)|
 \le|\{x\in B_3:S_v(x)>t\}|.
 \label{A2EQX100}
\end{align}
To use the same distribution function on both sides of
\eqref{A2EQX100}, we need $B_{5/2}$ in the last term. A vertex
$z\in B_{5/2}$ may have a contact point outside $B_{5/2}$.
We will choose the lower threshold for $\lambda$ as a function
of $5/2-|z|$ so that every contact point $x$ satisfies
$|x-z|<5/2-|z|$.

Write $M=\sup_{B_4}v$. For $z\in B_{5/2}$ and any contact point
$x$ of $P^v_{z,\lambda}$, \eqref{E:contactmax} gives
\begin{align}
\begin{split}
 \lambda|x-z|
 &\le v(x)-\sup_{y\in B(z,r)}
       \big(v(y)-\lambda|y-z|\big)\\
 &\le M-\sup_{B(z,r)}v+\lambda r,\qquad 0<r\le1/4.
\end{split}
 \label{E:contactdistance}
\end{align}

To bound the right-hand side of \eqref{E:contactdistance}, we prove
an analogue of Hadamard's three-sphere inequality under
\eqref{A2EQ01}.

\begin{lemma}\label{A2L03}
If $\overline{B(z,R)}\subset B_4$ and $0<r\le R/2$, then
\begin{align}
 M-\sup_{B(z,r)}v
 \lec_n\left(LR+M-\sup_{B(z,R/2)}v\right)
 \begin{cases}
 \log(R/r),&n=2,\\
 (R/r)^{n-2},&n\ge3.
 \end{cases}
 \label{A2EQ04}
\end{align}
\end{lemma}

\begin{proof}
We may assume $\sup_{B(z,R/2)}v>-\infty$.
We want a barrier $\phi$ with $\Delta\phi>0$ and
$|\nabla\phi|\ge1$ on $r/2<|x-z|<R$.
Adding $|x-z|-R$ to a radial harmonic function on this annulus
and extending by a constant on the inner ball, we set
\begin{align*}
 \phi(x)=\int_{\max\{|x-z|,r/2\}}^R
 \left[2\left(\frac Rs\right)^{n-1}-1\right]\dd s,
 \qquad x\in\overline{B(z,R)}.
\end{align*}
By radial differentiation, for $r/2<|x-z|<R$,
\begin{align}
 |\nabla\phi(x)|=2\left(\frac R{|x-z|}\right)^{n-1}-1\ge1
 \andand
 \Delta\phi(x)=\frac{n-1}{|x-z|}>0.
 \label{E:radialbarrier}
\end{align}
Fix
\begin{align*}
 t>\max\left\{L,\frac2R\left(M-\sup_{B(z,R/2)}v\right)\right\}
\end{align*}
and let $x$ maximize $v+t\phi$ on $\overline{B(z,R)}$.
Since $\phi\ge R/2$ on $B(z,R/2)$ and $\phi=0$ on $\partial B(z,R)$,
\begin{align*}
 v(x)+t\phi(x)
 \ge\sup_{B(z,R/2)}v+\frac{tR}{2}
 >M\ge\sup_{\partial B(z,R)}(v+t\phi).
\end{align*}
Thus $x\in B(z,R)$. If $|x-z|>r/2$, the upper test
$P=v(x)+t(\phi(x)-\phi)$ at $x$ satisfies, by \eqref{E:radialbarrier},
\begin{align*}
 |\nabla P(x)|\ge t>L
 \andand
 \Delta P(x)=-t\Delta\phi(x)<0,
\end{align*}
contrary to \eqref{A2EQ01}. Hence $|x-z|\le r/2$, and
\begin{align*}
 M-\sup_{B(z,r)}v
 &\le M-v(x)<t\phi(x)
 \le 2t\int_{r/2}^R\left(\frac Rs\right)^{n-1}\dd s
 \lec_n tR
 \begin{cases}
 \log(R/r),&n=2,\\
 (R/r)^{n-2},&n\ge3.
 \end{cases}
\end{align*}
Taking the infimum over $t$ gives \eqref{A2EQ04}.
\end{proof}

For fixed $R$, Remark~\ref{R:sharp} shows that the dependence
on $r$ in \eqref{A2EQ04} is optimal.

\begin{proof}[Proof of Theorem~\ref{A2TH01}]
We first establish the Harnack-type estimate
\begin{align}
 M-\sup_{B(z,1/4)}v
 \lec_n L+M-\sup_{B_1}v,
 \qquad z\in B_{5/2},
 \label{E:unitgrowth}
\end{align}
by a standard iteration argument based on
Lemma~\ref{A2L03}.

Let $r>0$ and let $z_1,z_2\in B_4$ satisfy
$|z_1-z_2|\le r$ and $\overline{B(z_2,4r)}\subset B_4$.
Since $B(z_1,r)\subset B(z_2,2r)$, applying
\eqref{A2EQ04} on $B(z_2,4r)$, we obtain
\begin{align}
 M-\sup_{B(z_2,r)}v
 \lec_n Lr+M-\sup_{B(z_2,2r)}v
 \le Lr+M-\sup_{B(z_1,r)}v.
 \label{A2EQ05}
\end{align}
Fix $z_0\in B_1$ with $v(z_0)>-\infty$ and let
$z\in B_4$. Choose $r>0$ such that
$\max\{|z_0|,|z|\}+4r<4$.
Set
\begin{align*}
 N=\max\{1,\lceil|z-z_0|/r\rceil\}
 \andand
 z_j=z_0+\frac jN(z-z_0),
 \qquad j=0,\ldots,N.
\end{align*}
Then
\begin{align*}
 |z_j-z_{j-1}|=\frac{|z-z_0|}{N}\le r
 \andand
 \overline{B(z_j,4r)}\subset B_4,
 \qquad j=1,\ldots,N.
\end{align*}
Iterating \eqref{A2EQ05} with $C_n\ge1$, we obtain
\begin{align}
\begin{split}
 M-\sup_{B(z,r)}v
 &\le C_n^N\left(M-\sup_{B(z_0,r)}v\right)
     +Lr\sum_{j=1}^N C_n^j\\
 &\le C_n^N(M-v(z_0))
     +Lr\sum_{j=1}^N C_n^j<\infty.
\end{split}
\label{E:iteration}
\end{align}
For every ball $B\Subset B_4$ centered at $z$,
choosing $r$ sufficiently small to apply \eqref{E:iteration},
yields
\begin{align*}
 \sup_B v\ge\sup_{B(z,r)}v>-\infty.
\end{align*}
For $z\in B_{5/2}$, we may take $r=1/4$, since
\begin{align*}
 \max\{|z_0|,|z|\}+4r<7/2<4
 \andand
 N=\max\{1,\lceil4|z-z_0|\rceil\}\le14.
\end{align*}
By \eqref{E:iteration}, we obtain
\begin{align*}
 M-\sup_{B(z,1/4)}v
 &\le C_n^N(M-v(z_0))
     +\frac L4\sum_{j=1}^N C_n^j\\
 &\lec_n L+M-v(z_0).
\end{align*}
Letting $v(z_0)\to\sup_{B_1}v$ proves
\eqref{E:unitgrowth}.
By homogeneity of \eqref{A2EQ01} and \eqref{A2EQendpoint}
with respect to $v$ and $L$, we may assume without loss
of generality that
\begin{align}
\label{A2EQX1001}
 L+M-\sup_{B_1}v<1.
\end{align}
For $z\in B_{5/2}$ and $0<r\le1/4$, we have
$\overline{B(z,1/2)}\subset B_4$.
Applying \eqref{A2EQ04} with $R=1/2$ and then using
\eqref{E:unitgrowth}, we obtain
\begin{align}
\begin{split}
 M-\sup_{B(z,r)}v
 &\lec_n
 \left(\frac L2+M-\sup_{B(z,1/4)}v\right)
 \begin{cases}
 \log(1/(2r)),&n=2,\\
 (1/(2r))^{n-2},&n\ge3
 \end{cases}\\
 &\lec_n
 \left(L+M-\sup_{B_1}v\right)r^{1-n}\\
 &\le r^{1-n}.
\end{split}
\label{E:local-lower}
\end{align}
We next estimate $|x-z|$ for every contact point
$x$ of $P^v_{z,\lambda}$ with $z\in B_{5/2}$.
By \eqref{E:contactdistance} and \eqref{E:local-lower},
taking $r=\lambda^{-1/n}\le1/4$, we obtain
\begin{align*}
 \lambda|x-z|
 \le M-\sup_{B(z,r)}v+\lambda r
 \lec_n r^{1-n}+\lambda r
 =2\lambda^{1-1/n}.
\end{align*}
Consequently,
\begin{align}
 |x-z|\le C_0\lambda^{-1/n},
 \qquad z\in B_{5/2},\quad\lambda\ge4^n.
 \label{E:localize}
\end{align}
To derive a distribution estimate from Lemma~\ref{L:cone},
we seek compact sets $K\subset B_{5/2}\times\R$
satisfying
\begin{align*}
 \Gamma_K(v)\subset B_{5/2}.
\end{align*} By \eqref{E:localize}
and the triangle inequality, for $z\in B_{5/2}$ and
$\lambda\ge4^n$, every contact point $x$ of
$P^v_{z,\lambda}$ satisfies
\begin{align}
\begin{split}
 \left(\frac52-|x|\right)\lambda^{1/n}
 \ge\left(\frac52-|z|\right)\lambda^{1/n}
       -|x-z|\lambda^{1/n}
 \ge\left(\frac52-|z|\right)\lambda^{1/n}-C_0.
\end{split}
\label{E:distance}
\end{align}
In particular, by \eqref{E:distance}, we have
$x\in B_{5/2}$ whenever
\begin{align*}
 \left(\frac52-|z|\right)\lambda^{1/n}>C_0.
\end{align*}
Set $d(x)=5/2-|x|$ for $x\in\overline B_3$ and define
\begin{align*}
 m(t)=|\{z\in B_{5/2}:d(z)^nS_v(z)>t^n\}|,
 \qquad t>0.
\end{align*}
Since $d\ge1/2$ on $B_2$, we have
\begin{align}
\begin{split}
 |\{z\in B_2:S_v(z)>\lambda\}|
 \le|\{z\in B_{5/2}:d(z)^nS_v(z)>2^{-n}\lambda\}|
 =m(\lambda^{1/n}/2).
\end{split}
\label{E:tail-reduction}
\end{align}
Thus, under the normalization \eqref{A2EQX1001}, to prove
\eqref{A2EQendpoint} it suffices to establish
\begin{align}
 m(t)\lec_n t^{-np_*},
 \qquad t>0.
 \label{E:weighted-tail}
\end{align}
By Tonelli's theorem and the substitution
$s=d(z)\lambda^{1/n}$, for which
$n\dd s/s=\dd\lambda/\lambda=\dd(\log\lambda)$,
we obtain
\begin{align}
\begin{split}
 F(t)&:=n\int_t^\infty m(s)\frac{\dd s}{s}
 =n\int_{B_{5/2}}
   \int_{t<s,\ s^n<d(z)^nS_v(z)}
   \frac{\dd s}{s}\dd z\\
 &=\int_{B_{5/2}}
   \int_{(t/d(z))^n<\lambda<S_v(z)}
   \frac{\dd\lambda}{\lambda}\dd z
 =|\{(z,\log\lambda):z\in B_{5/2},\
       t<d(z)\lambda^{1/n},\ \lambda<S_v(z)\}|.
\end{split}
\label{E:layer}
\end{align}
Fix $t\ge10+C_0$ and an arbitrary compact set
\begin{align*}
 K\subset\{(z,\log\lambda):z\in B_{5/2},\
 t<d(z)\lambda^{1/n},\ \lambda<S_v(z)\}.
\end{align*}
For every $(z,\log\lambda)\in K$, we have
\begin{align*}
 S_v(z)>\lambda>
 \left(\frac{t}{d(z)}\right)^n
 \ge4^n>L.
\end{align*}
By \eqref{E:distance}, every contact point $x$
of $P^v_{z,\lambda}$ satisfies
\begin{align*}
 \left(\frac52-|x|\right)\lambda^{1/n}
 =d(x)\lambda^{1/n}
 \ge d(z)\lambda^{1/n}-C_0
 >t-C_0>0.
\end{align*}
Consequently, $\Gamma_K(v)\subset B_{5/2}\subset B_3$,
and Lemma~\ref{L:cone} applies.
By \eqref{E:contactslope}, for a.e.
$x\in\Gamma_K(v)$, we have
\begin{align*}
 d(x)^nS_v(x)\ge d(x)^n\lambda>(t-C_0)^n.
\end{align*}
Thus, by \eqref{E:measure},
\begin{align*}
 p_*|K|
 \le|\Gamma_K(v)|
 \le|\{x\in B_{5/2}:
          d(x)^nS_v(x)>(t-C_0)^n\}|
 =m(t-C_0).
\end{align*}
By inner regularity and \eqref{E:layer}, we obtain
\begin{align*}
 p_*F(t)\le m(t-C_0),
 \qquad t\ge10+C_0.
\end{align*}
Replacing $t$ by $t+C_0$ gives
\begin{align}
 p_*F(t+C_0)\le m(t),
 \qquad t\ge10.
 \label{E:shifted-tail}
\end{align}
By \eqref{E:shifted-tail} and the monotonicity of $m$, we have
\begin{align}
\begin{split}
 p_*F(t)
 &=p_*F(t+C_0)+np_*\int_t^{t+C_0}m(s)\frac{\dd s}{s}\\
 &\le\left(1+np_*\log\left(1+\frac{C_0}{t}\right)\right)m(t)\\
 &\le\left(1+\frac{C_n}{t}\right)m(t),
 \qquad t\ge10.
\end{split}
\label{E:good}
\end{align}
In particular, we get
\[
F(10)
\le p_*^{-1}\left(1+\frac{C_n}{10}\right)m(10)
\le p_*^{-1}\left(1+\frac{C_n}{10}\right)|B_{5/2}|
\lec_n 1.
\] By \eqref{E:layer},
\begin{align*}
 F(t)=F(10)-n\int_{10}^t m(s)\frac{\dd s}{s},
 \qquad t\ge10.
\end{align*}
Since
\begin{align*}
 0\le\frac{m(s)}s
 \le\frac{|B_{5/2}|}{10},
 \qquad s\ge10,
\end{align*}
we have $m(s)/s\in L^1_{\mathrm{loc}}([10,\infty))$.
Thus, by the fundamental theorem of calculus for Lebesgue
integrals, $F$ is locally absolutely continuous on
$[10,\infty)$ and
\begin{align*}
 F'(t)=-\frac{nm(t)}t
 \qquad\text{a.e.}
\end{align*}
Thus \eqref{E:good} gives
\begin{align*}
 F'(t)+\frac{np_*}{t+C}F(t)\le0
 \qquad\text{a.e. on }[10,\infty).
\end{align*}
By Gr\"onwall's inequality,
\begin{align*}
 F(t)\le
 F(10)\left(\frac{10+C}{t+C}\right)^{np_*}
 \lec_n t^{-np_*},
 \qquad t\ge10.
\end{align*}
Combining \eqref{E:layer} with the monotonicity of $m$,
we obtain
\begin{align*}
 m(t)
 \le\frac1{\log2}\int_{t/2}^t m(s)\frac{\dd s}{s}
 \le\frac{F(t/2)}{n\log2}
 \lec_n t^{-np_*},
 \qquad t\ge20.
\end{align*}
Since $m(t)\le|B_{5/2}|$ for $0<t<20$,
this proves \eqref{E:weighted-tail}.
Combining \eqref{E:weighted-tail} and
\eqref{E:tail-reduction} and scaling back,
we obtain \eqref{A2EQendpoint}.
\end{proof}

\begin{proof}[Proof of Corollaries~\ref{A2C01} and~\ref{A2C02}]
By \eqref{E:iteration}, we have $\sup_B v>-\infty$
for every ball $B\Subset B_4$.
By \eqref{A2EQendpoint} and the embedding
$L^{p_*,\infty}(B_2)\subset L^p(B_2)$, we obtain
\begin{align}
 \|(S_v)_+\|_{L^p(B_2)}
 \lec_{n,p} L+\sup_{B_4}v-\sup_{B_1}v,
 \qquad 1\le p<p_*.
 \label{E:slope-Lp}
\end{align}
In particular, $S_v(x)<\infty$ and hence $v(x)>-\infty$
for a.e. $x\in B_2$.
By \eqref{A2EQcone}, for a.e. $x\in B_2$, we have
\begin{align*}
 v(y)-v(x)\le(S_v(x))_+|y-x|,
 \qquad y\in B_3.
\end{align*}
Taking suprema over $y\in B(x,t)$ with $0<t\le1$ and
$y\in B_1$, respectively, and using \eqref{A2EQd}, we obtain
\begin{align}
 0\le d_v(x,t)
 =\frac{\sup_{B(x,t)}v-\sup_{B(x,t/2)}v}{t}
 \le\frac{\sup_{B(x,t)}v-v(x)}{t}
 \le(S_v(x))_+
 \label{E:increment}
\end{align}
and
\begin{align}
 0\le\sup_{B_4}v-v(x)
 =\sup_{B_4}v-\sup_{B_1}v+\sup_{B_1}v-v(x)
 \le\sup_{B_4}v-\sup_{B_1}v+3(S_v(x))_+,
 \label{E:increment2}
\end{align}
where we used $|y-x|\le3$ for $y\in B_1$ and $x\in B_2$.
The supremum in \eqref{A2EQmax} is measurable since
$\sup_{B(x,t)}v$ is lower semicontinuous in $x$
and left continuous in $t$.
Combining \eqref{E:slope-Lp} and \eqref{E:increment}
gives \eqref{A2EQmax} and, with $t=2s$, \eqref{A2EQ02}.
This proves Corollary~\ref{A2C01}.

To prove Corollary~\ref{A2C02}, note that
$(S_v)_+\in L^p(B_2)$ by \eqref{E:slope-Lp}.
Thus \eqref{E:increment2} implies that $v\in L^p(B_2)$
for $1\le p<p_*$.
For any unit vector $e$ and $0<t<1$, applying
\eqref{A2EQcone} at $x$ and $x+te$ gives
\begin{align*}
 \left|\frac{v(x+te)-v(x)}{t}\right|
 \le\max\{(S_v(x))_+,(S_v(x+te))_+\}
\end{align*}
for a.e. $x\in B_{2-t}$.
Thus, for $\psi\in C_c^\infty(B_2)$, by continuity
of translations in $L^1$, we obtain
\begin{align*}
 |\langle\partial_e v,\psi\rangle|
 &=\lim_{t\to0^+}
 \left|\int_{B_{2-t}}
 \frac{v(x+te)-v(x)}{t}\psi(x)\dd x\right|\\
 &\le\lim_{t\to0^+}\int_{B_{2-t}}
 \max\{(S_v(x))_+,(S_v(x+te))_+\}|\psi(x)|\dd x\\
 &=\int_{B_2}(S_v)_+|\psi|\dd x.
\end{align*}
Since $C_c^\infty(B_2)$ is dense in
$L^1(B_2,(S_v)_+\dd x)$,
by the $L^1$ duality theorem
\cite[Theorem~4.14]{Brezis}, $\partial_e v$ is represented
by a function satisfying
\begin{align*}
 |\partial_e v|\le(S_v)_+
 \qquad\text{a.e. in }B_2.
\end{align*}
Taking $e=e_i$ for $i=1,\ldots,n$, we obtain
\begin{align}
 |\nabla v|
 =\left(\sum_{i=1}^n|\partial_i v|^2\right)^{1/2}
 \le\sqrt n(S_v)_+
 \qquad\text{a.e. in }B_2.
 \label{E:gradient-slope}
\end{align}
Thus, by \eqref{E:slope-Lp}, we have
$v\in W^{1,p}(B_2)$ for $1\le p<p_*$.
Combining \eqref{E:gradient-slope} with
\eqref{E:slope-Lp} and \eqref{A2EQendpoint} yields
\eqref{E:stronggrad} and \eqref{A2EQ03}.

Finally, by \eqref{E:iteration}, translation, and rescaling,
we obtain $v\in W_{\mathrm{loc}}^{1,p}(B_4)$ for $1\le p<p_*$.
This completes the proof of Corollary~\ref{A2C02}.
\end{proof}

\subsection{An interior estimate in the plane}\label{Scompact}

Suppose $v$ is upper semicontinuous on $B_R\subset\R^2$,
satisfies \eqref{A2EQ01}, and
$-\infty<\sup_{B_{R'}}v\le\sup_{B_R}v<\infty$,
where $0<R'<R$. We claim that
\begin{align}
 \int_{B_{R'}}\left(\sup_{B_R}v-v(y)+|\nabla v(y)|
 +\frac{\sup_{B(y,t)}v-v(y)}t\right)\dd y
 \lec_{R',R} L+\sup_{B_R}v-\sup_{B_{R'}}v,
 \qquad 0<t\le\frac{R-R'}8.
 \label{E:interior}
\end{align}
Set $\rho=(R-R')/8$. Since $R'+4\rho<R$, rescaling
\eqref{A2EQ05} to $B_R$ and iterating along $[z_0,z]$
for $z_0,z\in B_{R'}$, as in \eqref{E:iteration},
requires at most $1+2R'/\rho$ steps.
Letting $v(z_0)\to\sup_{B_{R'}}v$, we obtain
\begin{align}
 \sup_{B_R}v-\sup_{B(z,\rho)}v
 \lec_{R',R} L+\sup_{B_R}v-\sup_{B_{R'}}v,
 \qquad z\in B_{R'}.
 \label{E:interior-growth}
\end{align}
By rescaling \eqref{E:slope-Lp}, \eqref{E:increment},
\eqref{E:increment2}, and \eqref{E:gradient-slope}
from $B_1$ to $B(z,\rho)$ with $p=1$ and using
$\sup_{B(z,4\rho)}v\le\sup_{B_R}v$, we obtain
\begin{align*}
 &\int_{B(z,\rho)}\left(\sup_{B_R}v-v(y)+|\nabla v(y)|
 +\frac{\sup_{B(y,t)}v-v(y)}t\right)\dd y\\
 &\qquad\lec_{R',R} L+\sup_{B_R}v-\sup_{B(z,\rho)}v
 \lec_{R',R} L+\sup_{B_R}v-\sup_{B_{R'}}v,
\end{align*}
where the last inequality follows from \eqref{E:interior-growth}.
Summing over a finite cover of $B_{R'}$ by such disks
proves \eqref{E:interior}.

\section{The planar upper bound}\label{Splanar}

By \eqref{EQ03} and Tonelli's theorem, to prove \eqref{EQ02},
it suffices to establish
\begin{align*}
 \frac1s\int_{B_{3/2}}\log\frac{M_x(2s)}{M_x(s)}\dd x
 \lec\sqrt{A\log(1+A)}+\log\frac{M_0(2)}{M_0(1)}
\end{align*}
for $s\sim(A\log(1+A))^{-1/2}$.
To apply \eqref{E:interior}, we construct $v$ satisfying
\eqref{A2EQ01} with $L\lec1/s$ and
\begin{align*}
 \log\frac{M_x(2s)}{M_x(s)}
 \lec1+\sup_{B(x,2s)}v-v(x),
\end{align*}
together with
\begin{align*}
 \sup_{B_{7/4}}v-\sup_{B_{3/2}}v
 \lec\frac1s+\log\frac{M_0(2)}{M_0(1)}.
\end{align*}
Since
\begin{align*}
 \Delta\log|u|=-V-|\nabla\log|u||^2
 \qquad\text{a.e. on }\{u\ne0\},
\end{align*}
$\log|u|$ need not satisfy \eqref{A2EQ01}.
We overcome this difficulty by factoring $2\partial u$
on $\{s|\nabla u|>|u|\}$.
We use again the factorization argument of \eqref{EQL0111},
but without introducing a positive multiplier.

\begin{proof}[Proof of Proposition~\ref{Tlocal}]
Without loss of generality, we may assume $M_0(2)<\infty$.
By homogeneity, we may further assume $M_0(2)\le1$.
Since $\Delta u=-Vu\in L^\infty(B_2)$, by interior
elliptic regularity, $u\in W^{2,p}_{\rm loc}(B_2)$
for every $1<p<\infty$.
By the rescaled factorization \eqref{EQL0111} and
the identity theorem on overlapping small disks,
$M_x(r)>0$ for every $B(x,r)\Subset B_2$.
Set
\begin{align}
 s=\frac1{C_0\sqrt{A\log(1+A)}},
 \label{EQ05}
\end{align}
where $C_0$ is a sufficiently large absolute constant
to be chosen throughout the proof.
Since $\bar\partial(2\partial u)=-Vu/2$, we have
\begin{align*}
 \left|\frac{\bar\partial(2\partial u)}{2\partial u}\right|
 =\left|\frac{Vu}{4\partial u}\right|
 \le\frac{As}{2}
 \qquad\text{on }\{s|\nabla u|>|u|\}.
\end{align*}
We seek a function $\xi$ such that $e^{-\xi}2\partial u$
is holomorphic on $\{s|\nabla u|>|u|\}$.
Since $\bar\partial(2\partial u)=-Vu/2$, by the product rule,
\begin{align*}
 \bar\partial(e^{-\xi}2\partial u)
 =e^{-\xi}\left(\bar\partial(2\partial u)
 -2\partial u\,\bar\partial\xi\right)
 =e^{-\xi}\left(-\frac{Vu}{2}
 -2\partial u\,\bar\partial\xi\right).
\end{align*}
Since $2s|\partial u|=s|\nabla u|>|u|\ge0$
on $\{s|\nabla u|>|u|\}$, it suffices to require
\begin{align*}
 \bar\partial\xi=-\frac{Vu}{4\partial u}
 \qquad\text{on }\{s|\nabla u|>|u|\}.
\end{align*}
Using the fundamental solution
$\bar\partial(1/(\pi z))=\delta_0$, as in the proof of
\eqref{EQL0111}, we define
\begin{align}
 \xi(z)=-\frac1{4\pi}
 \int_{\{\zeta\in B_2:s|\nabla u(\zeta)|>|u(\zeta)|\}}
 \frac{V(\zeta)u(\zeta)}
 {\partial u(\zeta)(z-\zeta)}\dd\zeta_1\dd\zeta_2.
 \label{E:truncated-cauchy}
\end{align}
Since
\begin{align*}
 \left|\frac{Vu}{4\partial u}\right|
 =\frac{|V||u|}{2|\nabla u|}
 \le\frac{As}{2}
 \qquad\text{a.e. on }\{s|\nabla u|>|u|\},
\end{align*}
the same argument as in the proof of \eqref{EQL0111}
gives $\xi\in C(\R^2)$, $\nabla\xi\in L^2(\R^2)$, and
\begin{align*}
 \bar\partial\xi=
 \begin{cases}
 -\dfrac{Vu}{4\partial u},
 &\text{in }\{x\in B_2:s|\nabla u|>|u|\},\\
 0,&\text{otherwise},
 \end{cases}
 \andand
 \|\bar\partial\xi\|_{L^\infty(\R^2)}\le\frac{As}{2}.
\end{align*}
Consequently, by the weak product rule and Weyl's lemma,
$e^{-\xi}2\partial u$ is holomorphic on
$\{s|\nabla u|>|u|\}$. Moreover,
\begin{align*}
 |e^{-\xi}2\partial u|
 =e^{-\operatorname{Re}\xi}|\nabla u|>0
 \qquad\text{on }\{s|\nabla u|>|u|\}.
\end{align*}
Thus
\begin{align}
 \Delta\log|e^{-\xi}2\partial u|=0
 \qquad\text{on }\{s|\nabla u|>|u|\}.
 \label{E:active-harmonic}
\end{align}

To construct $v$ satisfying \eqref{A2EQ01},
we approximate $\operatorname{Re}\xi$ by a Lipschitz function.
For distinct $x,y\in B_2$, splitting the integral in
\eqref{E:truncated-cauchy} into $B(x,2|x-y|)$ and its
complement and using
\begin{align*}
 B(x,2|x-y|)\subset B(y,3|x-y|)
\andand
 |y-\zeta|\ge\frac12|x-\zeta|
 \quad \text{for} \quad \zeta\notin B(x,2|x-y|),
\end{align*}
we obtain
\begin{align*}
 |\xi(x)-\xi(y)|
 &\lec As\int_{B_2}
 \left|\frac1{x-\zeta}-\frac1{y-\zeta}\right|
 \dd\zeta_1\dd\zeta_2\\
 &\lec As\left(
 \int_{B(x,2|x-y|)}\frac{\dd\zeta_1\dd\zeta_2}{|x-\zeta|}
 +\int_{B(y,3|x-y|)}\frac{\dd\zeta_1\dd\zeta_2}{|y-\zeta|}
 +|x-y|\int_{B_2\setminus B(x,2|x-y|)}
 \frac{\dd\zeta_1\dd\zeta_2}{|x-\zeta|^2}\right)\\
 &\lec As\left(|x-y|
 +|x-y|\int_{|x-y|}^4\frac{\dd r}{r}\right)
 =As|x-y|\left(1+\log\frac4{|x-y|}\right)\\
 &\lec As|x-y|\log\left(1+\frac1{|x-y|}\right).
\end{align*}
Since
\begin{align*}
 1+\frac1{|x-y|}
 \le(1+s^{-1})\left(1+\frac{s}{|x-y|}\right),
\end{align*}
we obtain
\begin{align}
\begin{split}
\label{A2XEQ10003}
 |\xi(x)-\xi(y)|
 &\lec As|x-y|\left(\log(1+s^{-1})+\log(1+\frac{s}{|x-y|})\right)\\
 &\lec As|x-y|
 \left(\log(1+s^{-1})+\frac{s}{|x-y|}\right)\\
 &\lec As^2\log(1+s^{-1})
 \left(\frac{|x-y|}{s}+1\right)
 \le\frac{|x-y|}{s}+1
\end{split}
\end{align}
for $C_0$ sufficiently large, where we used $s\le1$ and,
by \eqref{EQ05} and $A\ge1$,
\begin{align*}
 As^2\log(1+s^{-1})
 &=\frac{\log(1+C_0\sqrt{A\log(1+A)})}
 {C_0^2\log(1+A)}
 \lec\frac{\log(1+C_0)}{C_0^2}.
\end{align*}
Define
\begin{align*}
 q(x)=\inf_{y\in B_2}
 \left(\operatorname{Re}\xi(y)+\frac{|x-y|}{s}\right),
 \qquad x\in B_2.
\end{align*}
According to \eqref{A2XEQ10003}, we get
\begin{align*}
 \operatorname{Re}\xi(x)-1
 \le\operatorname{Re}\xi(y)+\frac{|x-y|}{s},
 \qquad x,y\in B_2.
\end{align*}
Taking the infimum over $y\in B_2$ and using $x\in B_2$,
we obtain
\begin{align*}
 \operatorname{Re}\xi(x)-1
 \le\inf_{y\in B_2}
 \left(\operatorname{Re}\xi(y)+\frac{|x-y|}{s}\right)
 =q(x)\le\operatorname{Re}\xi(x).
\end{align*}
Moreover, by the triangle inequality, for $x_1,x_2\in B_2$,
\begin{align*}
 q(x_1)
 \le\inf_{y\in B_2}
 \left(\operatorname{Re}\xi(y)+\frac{|x_2-y|}{s}
 +\frac{|x_1-x_2|}{s}\right)
 =q(x_2)+\frac{|x_1-x_2|}{s}.
\end{align*}
Interchanging $x_1$ and $x_2$, we conclude that
\begin{align}
 0\le\operatorname{Re}\xi-q\le1
 \andand
 \operatorname{Lip}(q)\le\frac1s.
 \label{E:lip-approx}
\end{align}
We now define
\begin{align}
 v=\log\left(\max\{e^{-q}|u|,se^{-\operatorname{Re}\xi}|\nabla u|\}\right),
 \quad\text{where}\quad \log0=-\infty.
 \label{E:logfield}
\end{align}
Since $u\in C^1(B_2)$ and $\xi\in C(B_2)$, $q\in C(B_2)$,
$v$ is upper semicontinuous on $B_2$.

To verify \eqref{A2EQ01}, let $P$ be an upper test of $v$
at $x$ with $v(x)>-\infty$. We distinguish two cases
according to whether $v(x)=\log|u(x)|-q(x)$ in
\eqref{E:logfield}.

\textit{Case I. $v(x)=\log|u(x)|-q(x)$.}
Then $u(x)\ne0$. Since
\begin{align*}
 P\ge v\ge\log|u|-q
\end{align*}
near $x$, with equality at $x$, $P-\log|u|$ touches
$-q$ from above at $x$. Thus, by \eqref{E:lip-approx},
\begin{align*}
 |\nabla(P-\log|u|)(x)|
 &=\limsup_{h\to0}
 \frac{(P-\log|u|)(x)-(P-\log|u|)(x+h)}{|h|}\\
 &\le\limsup_{h\to0}\frac{q(x+h)-q(x)}{|h|}
 \le\frac1s.
\end{align*}
Moreover, by \eqref{E:logfield},
\begin{align*}
 e^{-q(x)}|u(x)|
 \ge se^{-\operatorname{Re}\xi(x)}|\nabla u(x)|.
\end{align*}
Consequently, by the triangle inequality and
\eqref{E:lip-approx},
\begin{align*}
 |\nabla P(x)|
 &\le|\nabla\log|u|(x)|
 +|\nabla(P-\log|u|)(x)|\\
 &\le\frac{|\nabla u(x)|}{|u(x)|}+\frac1s
 \le\frac{e^{\operatorname{Re}\xi(x)-q(x)}+1}{s}
 \le\frac{e+1}{s}.
\end{align*}

\textit{Case II. $v(x)>\log|u(x)|-q(x)$.}
By \eqref{E:logfield} and \eqref{E:lip-approx},
\begin{align*}
 s|\nabla u(x)|>e^{\operatorname{Re}\xi(x)-q(x)}|u(x)|
 \ge|u(x)|.
\end{align*}
By continuity of $u$, $\nabla u$, $\xi$, and $q$, we have
\begin{align*}
 s|\nabla u|>e^{\operatorname{Re}\xi-q}|u|\ge|u|
 \qquad\text{near }x.
\end{align*}
Thus, by \eqref{E:logfield},
\begin{align*}
 v=\log\left(se^{-\operatorname{Re}\xi}|\nabla u|\right)
 =\log|e^{-\xi}2\partial u|+\log s
 \qquad\text{near }x.
\end{align*}
By the contact condition and \eqref{E:active-harmonic},
\begin{align*}
 \Delta P(x)\ge\Delta v(x)
 =\Delta\log|e^{-\xi}2\partial u|(x)=0.
\end{align*}

Combining Cases I and II, we conclude that $v$ satisfies
\eqref{A2EQ01} with $L=(e+1)/s$.

By Tonelli's theorem and \eqref{EQ03}, we obtain
\begin{align}
\begin{split}
 \HH^1(Z_u\cap B_1)
 &=\frac1{\pi s^2}\int_{B_{3/2}}
 \HH^1(Z_u\cap B_1\cap B(x,s))\dd x\\
 &\lec\frac1s\int_{B_{3/2}}
 \left(1+\log\frac{M_x(2s)}{M_x(s)}\right)\dd x,
\end{split}
\label{E:length-doubling}
\end{align}
where, for $C_0$ sufficiently large in \eqref{EQ05},
we used $As^2\le c$ with $c$ as in Lemma~\ref{Lfan},
$\HH^1(Z_u\cap B_1)<\infty$ by \eqref{EQ03} on a finite cover,
and
\begin{align*}
 \int_{B_{3/2}}\mathbf1_{B(x,s)}(y)\dd x
 =|B(y,s)|=\pi s^2,\quad\text{for}\quad y\in B_1.
\end{align*}
We next prove
\begin{align}
 \HH^1(Z_u\cap B_1)
 \lec\frac1s+\frac1s\int_{B_{3/2}}
 \left(\sup_{B(x,2s)}v-v(x)\right)\dd x.
 \label{E:length-v}
\end{align}
To this end, by \eqref{E:logfield}, \eqref{E:lip-approx},
and the interior elliptic estimate \cite{GT}, we have
\begin{align}
\begin{split}
 |u(x)|
 &\le e^{v(x)+q(x)}
 =\max\{|u(x)|,
 se^{q(x)-\operatorname{Re}\xi(x)}|\nabla u(x)|\}\\
 &\le\max\{|u(x)|,s|\nabla u(x)|\}
 \le CM_x(s),
 \quad\text{for}\quad x\in B_{7/4},
\end{split}
\label{EQ08}
\end{align}
where we used $q\le\operatorname{Re}\xi$ and
$s|\nabla u(x)|\lec(1+As^2)M_x(s)$, taking
$C_0$ sufficiently large so that $As^2\le1$ and
$B(x,s)\Subset B_2$ for $x\in B_{7/4}$.
To derive \eqref{E:length-v} from \eqref{E:length-doubling},
we consider $x\in B_{3/2}$ with $v(x)>-\infty$.
Taking the supremum over $B(x,2s)$ in the first inequality
of \eqref{EQ08}, we obtain
\begin{align*}
 \log M_x(2s)
 =\sup_{B(x,2s)}\log|u|
 \le\sup_{B(x,2s)}(v+q).
\end{align*}
Moreover, by the last bound in \eqref{EQ08},
\begin{align*}
 \log M_x(s)\ge v(x)+q(x)-\log C.
\end{align*}
Combining the above estimates, we obtain
\begin{align}
\begin{split}
 \log\frac{M_x(2s)}{M_x(s)}
 &=\log M_x(2s)-\log M_x(s)\\
 &\le\sup_{B(x,2s)}(v+q)-v(x)-q(x)+\log C\\
 &\le\sup_{B(x,2s)}v-v(x)
 +\sup_{B(x,2s)}q-q(x)+\log C\\
 &\lec1+\sup_{B(x,2s)}v-v(x),
\end{split}
\label{E:growth-v}
\end{align}
where we used $\operatorname{Lip}(q)\le1/s$ in
\eqref{E:lip-approx}.
For $v(x)=-\infty$, \eqref{E:growth-v} holds trivially,
since $\sup_{B(x,2s)}v>-\infty$ by \eqref{EQ08}
and $M_x(2s)>0$.
Combining \eqref{E:length-doubling} and
\eqref{E:growth-v} proves \eqref{E:length-v}.

Combining \eqref{E:length-v} with \eqref{E:interior},
we obtain
\begin{align}
\begin{split}
 \HH^1(Z_u\cap B_1)
 &\lec\frac1s+\frac1s\int_{B_{3/2}}
 \left(\sup_{B(x,2s)}v-v(x)\right)\dd x\\
 &\lec\frac1s+\sup_{B_{7/4}}v-\sup_{B_{3/2}}v,
\end{split}
\label{E:length-osc}
\end{align}
where we applied \eqref{E:interior} with
$R'=3/2$, $R=7/4$, $t=2s$, and $L=(e+1)/s$,
taking $C_0$ sufficiently large so that
$t\le(R-R')/8$.

Finally, by \eqref{E:length-osc}, \eqref{EQ08},
and \eqref{E:lip-approx},
\begin{align}
\begin{split}
 \HH^1(Z_u\cap B_1)
 &\lec\frac1s+\sup_{B_{7/4}}v-\sup_{B_{3/2}}v\\
 &\lec\frac1s+\log\frac{C}{M_0(1)}
 +\sup_{B_2}q-\inf_{B_2}q\\
 &\lec\frac1s+\log\frac1{M_0(1)},
\end{split}
\label{E:local-length}
\end{align}
where, by \eqref{EQ08} and the normalization $M_0(2)\le1$,
\begin{align}
 \sup_{B_{7/4}}v
 \le\log(CM_0(2))-\inf_{B_2}q
 \le\log C-\inf_{B_2}q
 \label{E:v-sup-upper}
\end{align}
and
\begin{align}
 \sup_{B_{3/2}}v
 \ge\sup_{B_1}v
 \ge\sup_{B_1}(\log|u|-q)
 \ge\log M_0(1)-\sup_{B_2}q.
 \label{E:v-sup-lower}
\end{align}
The last inequality in \eqref{E:local-length} follows from
$\operatorname{Lip}(q)\le1/s$ in \eqref{E:lip-approx}.
Applying \eqref{E:local-length} to $u/M_0(2)$
and using \eqref{EQ05} proves \eqref{EQ02}.
\end{proof}

\section{The upper bound on closed surfaces}\label{Ssurface}

To apply \eqref{EQ02} in overlapping isothermal charts,
we first establish a comparison between $M_z(r)$ and
$M_0(1)$ for $B(z,r)\subset B_1$.
Under the hypotheses of Proposition~\ref{Tlocal} and
the normalization $M_0(2)\le1$, we claim that
\begin{align}
 \log\frac1{M_z(r)}
 \lec_r\sqrt{A\log(1+A)}+\log\frac1{M_0(1)}
 \label{E:local-sup}
\end{align}
for every $B(z,r)\subset B_1$.

Let $s,\xi,q,v$ be as in the proof of
Proposition~\ref{Tlocal}, with $C_0$ in \eqref{EQ05}
chosen sufficiently large, depending only on $r$,
so that $2s\le r$.
By \eqref{EQ08} and the normalization $M_0(2)\le1$,
we derive
\begin{align*}
 \log C-v(x)-q(x)
 \ge\log\frac1{M_x(s)}
 \ge\log\frac1{M_0(2)}\ge0,
 \qquad x\in B_{3/2}.
\end{align*}
Consequently, we obtain
\begin{align}
\begin{split}
 \frac{\pi r^2}{4}\log\frac1{M_z(r)}
 &=\int_{B(z,r/2)}\log\frac1{M_z(r)}\dd x\\
 &\le\int_{B(z,r/2)}\log\frac1{M_x(s)}\dd x\\
 &\le\int_{B(z,r/2)}(\log C-v(x)-q(x))\dd x\\
 &\le\int_{B_{3/2}}(\log C-v(x)-q(x))\dd x,
\end{split}
\label{E:local-sup-integral}
\end{align}
where we used $B(x,s)\subset B(z,r)$ for
$x\in B(z,r/2)$ since $2s\le r$.
By \eqref{E:v-sup-lower} and \eqref{E:lip-approx},
we get
\begin{align*}
 \log C-v(x)-q(x)
 &\le\sup_{B_{7/4}}v-v(x)
 +\log\frac C{M_0(1)}+\sup_{B_2}q-q(x)\\
 &\le\sup_{B_{7/4}}v-v(x)
 +\log\frac C{M_0(1)}+\frac4s.
\end{align*}
Integrating over $B_{3/2}$ and applying \eqref{E:interior}
with the same parameters as in \eqref{E:length-osc},
we obtain
\begin{align}
\begin{split}
 \int_{B_{3/2}}(\log C-v(x)-q(x))\dd x
 &\lec\int_{B_{3/2}}
 \left(\sup_{B_{7/4}}v-v(x)\right)\dd x
 +\frac1s+\log\frac C{M_0(1)}\\
 &\lec\frac1s+\sup_{B_{7/4}}v-\sup_{B_{3/2}}v
 +\log\frac C{M_0(1)}\\
 &\lec\frac1s+2\log\frac C{M_0(1)}
 +\sup_{B_2}q-\inf_{B_2}q\\
 &\lec\frac1s+\log\frac1{M_0(1)},
\end{split}
\label{E:v-growth-bound}
\end{align}
where we used \eqref{E:interior} in the second inequality,
\eqref{E:v-sup-upper} and \eqref{E:v-sup-lower} in the third
inequality, and \eqref{E:lip-approx} in the last inequality.
Combining \eqref{E:local-sup-integral},
\eqref{E:v-growth-bound}, and \eqref{EQ05}
proves \eqref{E:local-sup}.

\begin{proof}[Proof of Theorem~\ref{Tsurface}\textup{(i)}]
By homogeneity, we may assume $\sup_M|u|=1$.
By compactness of $M$, fix isothermal charts
$\kappa_1,\ldots,\kappa_N$ on neighborhoods of
$\overline B_2$ such that
\begin{align*}
 M=\bigcup_{j=1}^N\kappa_j(B_1)
 \andand
 \kappa_j^*g=e^{2\omega_j}|dx|^2.
\end{align*}
Set $u_j=u\circ\kappa_j$ and
$V_j=e^{2\omega_j}(V\circ\kappa_j)$.
By the expression for the Laplace--Beltrami operator
in isothermal coordinates,
\begin{align*}
 0=(\Delta_g u+Vu)\circ\kappa_j
 =e^{-2\omega_j}(\Delta u_j+V_ju_j).
\end{align*}
Moreover,
\begin{align*}
 1+\|V_j\|_{L^\infty(B_2)}
 \le1+\|e^{2\omega_j}\|_{L^\infty(B_2)}\|V\|_\infty
 \le C_gA.
\end{align*}
By the unique continuation argument in the proof of
Proposition~\ref{Tlocal} and connectedness of $M$,
we have $\sup_{B_1}|u_j|>0$ for every $j$.
If $\kappa_i(B_1)\cap\kappa_j(B_1)\ne\varnothing$,
choose a disk $B(z,r)\Subset B_1$ such that
$\kappa_i(B(z,r))\subset\kappa_j(B_1)$.
Then
\begin{align*}
 \sup_{B(z,r)}|u_i|
 =\sup_{\kappa_i(B(z,r))}|u|
 \le\sup_{\kappa_j(B_1)}|u|
 =\sup_{B_1}|u_j|.
\end{align*}
Since $\sup_{B_2}|u_i|\le1$, by \eqref{E:local-sup},
\begin{align}
 \log\frac1{\sup_{B_1}|u_j|}
 \le\log\frac1{\sup_{B(z,r)}|u_i|}
 \lec_g\sqrt{A\log A}
 +\log\frac1{\sup_{B_1}|u_i|}.
 \label{E:chart-step}
\end{align}
Since the disks $B(z,r)$ are fixed independently of $u$
and $V$ for the finitely many intersecting pairs of charts,
the implicit constant depends only on $(M,g)$.

Since $\sup_M|u|=1$, there exists an index $i_0$ such that
$\sup_{B_1}|u_{i_0}|=1$.
By connectedness of $M$, for every $j$ there exists a chain
$i_0,i_1,\ldots,i_m=j$, with $m\le N-1$, such that
\begin{align*}
 \kappa_{i_{\ell-1}}(B_1)\cap\kappa_{i_\ell}(B_1)
 \ne\varnothing,\qquad \ell=1,\ldots,m.
\end{align*}
Iterating \eqref{E:chart-step} along this chain
with a fixed constant $C_g\ge1$, we obtain
\begin{align}
\begin{split}
 \log\frac1{\sup_{B_1}|u_j|}
 &\le C_g^m\log\frac1{\sup_{B_1}|u_{i_0}|}
 +\sqrt{A\log A}\sum_{\ell=1}^m C_g^\ell\\
 &\le\sqrt{A\log A}\sum_{\ell=1}^{N-1}C_g^\ell
 \lec_g\sqrt{A\log A}.
\end{split}
\label{E:chart-growth}
\end{align}
By \eqref{EQ02}, $\sup_{B_2}|u_j|\le1$, and
\eqref{E:chart-growth}, we obtain
\begin{align*}
 \HH^1(Z_{u_j}\cap B_1)
 &\lec_g\sqrt{A\log A}
 +\log\frac{\sup_{B_2}|u_j|}{\sup_{B_1}|u_j|}\\
 &\lec_g\sqrt{A\log A}
 +\log\frac1{\sup_{B_1}|u_j|}
 \lec_g\sqrt{A\log A}.
\end{align*}
Consequently, by the Lipschitz continuity of $\kappa_j$
on $\overline B_1$,
\begin{align*}
 \HH_g^1(Z_u)
 &\le\sum_{j=1}^N
 \HH_g^1\big(\kappa_j(Z_{u_j}\cap B_1)\big)\\
 &\lec_g\sum_{j=1}^N\HH^1(Z_{u_j}\cap B_1)
 \lec_g\sqrt{A\log A}.
\end{align*}
This proves \eqref{EQ01}.
\end{proof}

\section{Sharpness of the logarithmic factor}\label{Ssharp}

We use the vanishing order construction from the work of
the authors~\cite{KX} on the planar Landis problem.
What matters here is that the holomorphic representation holds
on a disk whose radius is independent of the vanishing order.

\begin{proof}[Proof of Theorem~\ref{Tsurface}\textup{(ii)}]
By \cite[Theorem~1 and (2.1), (4.2)]{KX}, for every sufficiently
large integer $n$, there exist smooth real functions $w_n,W_n$
on $\R^2$ and a constant $b_n>0$ such that
\begin{align*}
 \Delta w_n=W_nw_n
 \andand
 \|W_n\|_\infty\lec\frac{n^2}{\log n}.
\end{align*}
Moreover,
\begin{align*}
 w_n=b_n
 \andand
 W_n=0
 \qquad\text{on }\R^2\setminus B_{7/8},
\end{align*}
and $w_n=\operatorname{Re}F_n$ in $B_{1/4}$, where $F_n$
is holomorphic in $B_{1/4}$ and has a zero of order $n$
at the origin and no other zeros.
Fix an isothermal chart $\kappa$ on a neighborhood of
$\overline B_1$ with $\kappa^*g=e^{2\omega}|dz|^2$.
Define $u_n,V_n$ on $M$ by
\begin{align*}
 (u_n(p),V_n(p))=
 \begin{cases}
 (w_n(z),-e^{-2\omega(z)}W_n(z)),&p=\kappa(z),\ z\in B_1,\\
 (b_n,0),&p\in M\setminus\kappa(B_1).
 \end{cases}
\end{align*}
Since $w_n=b_n$ and $W_n=0$ on $B_1\setminus B_{7/8}$,
we have $u_n,V_n\in C^\infty(M)$ and $u_n\not\equiv0$.
By the expression for the Laplace--Beltrami operator in
isothermal coordinates,
\begin{align*}
 (\Delta_g u_n+V_nu_n)\circ\kappa
 =e^{-2\omega}(\Delta w_n-W_nw_n)=0
 \qquad\text{in }B_1.
\end{align*}
Since $u_n=b_n$ and $V_n=0$ on $M\setminus\kappa(B_1)$,
we obtain
\begin{align*}
 \Delta_g u_n+V_nu_n=0
 \quad\text{on }M
 \andand
 \|V_n\|_\infty
 \le\|e^{-2\omega}\|_{L^\infty(B_1)}\|W_n\|_\infty
 \le C_g\frac{n^2}{\log n}.
\end{align*}
By the argument principle, for every $0<t<1/4$,
\begin{align*}
 \deg_{\partial B_t}\left(\frac{F_n}{|F_n|}\right)
 =\frac1{2\pi i}\int_{\partial B_t}
 \frac{F_n'}{F_n}\dd z
 =n.
\end{align*}
Since
\begin{align*}
 Z_{w_n}\cap\partial B_t
 =\left\{z\in\partial B_t:
          \frac{F_n(z)}{|F_n(z)|}=\pm i\right\}
\end{align*}
and each of $i$ and $-i$ has at least $n$ distinct
preimages under $F_n/|F_n|$, we obtain
\begin{align*}
 \#(Z_{w_n}\cap\partial B_t)\ge2n.
\end{align*}
Since $Z_{w_n}\cap B_{1/4}$ is countably $1$-rectifiable
and
\begin{align*}
 |D_\tau(|z|)|
 =\left|\frac{z}{|z|}\cdot\tau\right|\le1
\end{align*}
at every regular zero of $w_n$, by the coarea formula
we obtain
\begin{align*}
 \HH_g^1(Z_{u_n})
 &\ge\int_{Z_{w_n}\cap B_{1/4}}e^{\omega}\dd\HH^1
 \ge c_g\HH^1(Z_{w_n}\cap B_{1/4})\\
 &\ge c_g\int_{Z_{w_n}\cap B_{1/4}}
          |D_\tau(|z|)|\dd\HH^1
 =c_g\int_0^{1/4}
          \#(Z_{w_n}\cap\partial B_t)\dd t
 \ge\frac{c_gn}{2}.
\end{align*}
Fix $c>0$ sufficiently small that $2C_gc^2\le1$.
For each sufficiently large $A$, set
$n=\lfloor c\sqrt{A\log A}\rfloor$. We then have
\begin{align*}
 \sqrt A\le\frac c2\sqrt{A\log A}
 \le n\le c\sqrt{A\log A}.
\end{align*}
Consequently,
\begin{align*}
 \|V_n\|_\infty
 \le C_g\frac{n^2}{\log n}
 \le2C_gc^2A\le A,\andand
 \HH_g^1(Z_{u_n})
 \ge\frac{c_gn}{2}
 \ge\frac{c_gc}{4}\sqrt{A\log A}.
\end{align*}
This completes the proof.
\end{proof}


\begin{thebibliography}{99}

\bibitem{Bakri}
L. Bakri,
Quantitative uniqueness for Schr\"odinger operator,
\emph{Indiana Univ. Math. J.} \textbf{61} (2012), 1565--1580.

\bibitem{BK}
J. Bourgain and C.~E. Kenig,
On localization in the continuous Anderson--Bernoulli
model in higher dimension,
\emph{Invent. Math.} \textbf{161} (2005), 389--426.

\bibitem{Brezis}
H.~Brezis,
\textit{Functional Analysis, Sobolev Spaces and Partial Differential Equations},
Universitext, Springer, New York, 2011.

\bibitem{Bruning}
J. Br\"uning,
\"Uber Knoten von Eigenfunktionen des Laplace--Beltrami-Operators,
\emph{Math. Z.} \textbf{158} (1978), 15--21.

\bibitem{CLP}
H.~A. Chang-Lara and E.~A. Pimentel,
Non-convex Hamilton--Jacobi equations with gradient constraints,
\emph{Nonlinear Anal.} \textbf{210} (2021), 112362.

\bibitem{Cheng}
S.~Y. Cheng,
Eigenfunctions and nodal sets,
\emph{Comment. Math. Helv.} \textbf{51} (1976), 43--55.

\bibitem{DKW}
B. Davey, C.~E. Kenig, and J.-N. Wang,
On Landis' conjecture in the plane when the potential
has an exponentially decaying negative part,
\emph{Algebra i Analiz} \textbf{31} (2019), 204--226.

\bibitem{DeLellis}
C. De Lellis,
\textit{Rectifiable Sets, Densities and Tangent Measures},
Zurich Lectures in Advanced Mathematics,
European Mathematical Society, Z\"urich, 2008.

\bibitem{DF1}
H. Donnelly and C. Fefferman,
Nodal sets of eigenfunctions on Riemannian manifolds,
\emph{Invent. Math.} \textbf{93} (1988), 161--183.

\bibitem{DF2}
H. Donnelly and C. Fefferman,
Nodal sets for eigenfunctions of the Laplacian on surfaces,
\emph{J. Amer. Math. Soc.} \textbf{3} (1990), 333--353.

\bibitem{Dong}
R.-T. Dong,
Nodal sets of eigenfunctions on Riemann surfaces,
\emph{J. Differential Geom.} \textbf{36} (1992), 493--506.

\bibitem{Fathi}
A. Fathi,
\textit{Weak KAM Theorem in Lagrangian Dynamics},
preliminary version no.~10, 2008.

\bibitem{GL}
N.~Garofalo and F.-H.~Lin,
Monotonicity properties of variational integrals,
$A_p$ weights and unique continuation,
\emph{Indiana Univ. Math. J.} \textbf{35} (1986),
245--268.

\bibitem{GT}
D.~Gilbarg and N.~S. Trudinger,
\textit{Elliptic Partial Differential Equations of Second Order},
reprint of the second edition, Classics in Mathematics, Springer, Berlin, 2001.

\bibitem{HS}
R.~Hardt and L.~Simon,
Nodal sets for solutions of elliptic equations,
\emph{J. Differential Geom.} \textbf{30} (1989), 505--522.

\bibitem{HarveyLawson}
F. R. Harvey and H. B. Lawson, Jr.,
\textit{Notes on the differentiation of quasi-convex functions},
\href{https://arxiv.org/abs/1309.1772}{arXiv:1309.1772}.

\bibitem{Hormander}
L.~H\"ormander,
\textit{Notions of Convexity},
Progress in Mathematics, vol.~127,
Birkh\"auser, Boston, 1994.

\bibitem{IS}
C.~Imbert and L.~Silvestre,
Estimates on elliptic equations that hold only where the gradient is large,
\emph{J. Eur. Math. Soc.} \textbf{18} (2016), 1321--1338.

\bibitem{JK}
D. Jerison and C.~E. Kenig,
Unique continuation and absence of positive eigenvalues
for Schr\"odinger operators,
\emph{Ann. of Math.} \textbf{121} (1985), 463--488.

\bibitem{KSW}
C.~E. Kenig, L. Silvestre, and J.-N. Wang,
On Landis' conjecture in the plane,
\emph{Comm. Partial Differential Equations}
\textbf{40} (2015), 766--789.

\bibitem{KL}
I.~Kukavica and L.~Li,
Nodal set for the Schr\"odinger equation under
a local growth condition,
\emph{Discrete Contin. Dyn. Syst. Ser. S}
\textbf{26} (2026), 328--351.

\bibitem{KX}
I.~Kukavica and Q.~Xu,
The sharp logarithmic loss in vanishing order for real planar
Schr\"odinger equations,
preprint (2026),
\href{https://arxiv.org/abs/2611.33801}
{arXiv:2611.33801}.

\bibitem{LBS}
K. Le Balc'h and D.~A. Souza,
Quantitative unique continuation for real-valued solutions
to second order elliptic equations in the plane,
\emph{Anal. PDE} \textbf{19} (2026), 1061--1106.

\bibitem{Lin}
F.-H.~Lin,
Nodal sets of solutions of elliptic and parabolic equations,
\emph{Comm. Pure Appl. Math.} \textbf{44} (1991),
287--308.

\bibitem{LogunovUpper}
A. Logunov,
Nodal sets of Laplace eigenfunctions:
polynomial upper estimates of the Hausdorff measure,
\emph{Ann. of Math.} \textbf{187} (2018), 221--239.

\bibitem{LogunovLower}
A. Logunov,
Nodal sets of Laplace eigenfunctions:
proof of Nadirashvili's conjecture and of the lower bound
in Yau's conjecture,
\emph{Ann. of Math.} \textbf{187} (2018), 241--262.

\bibitem{LMsurface}
A. Logunov and E. Malinnikova,
Nodal sets of Laplace eigenfunctions:
estimates of the Hausdorff measure in dimensions two and three,
in \textit{50 Years with Hardy Spaces},
Oper. Theory Adv. Appl., vol.~261,
Birkh\"auser, Cham, 2018, 333--344.

\bibitem{LMNN}
A.~Logunov, E.~Malinnikova, N.~Nadirashvili,
and F.~Nazarov,
The Landis conjecture on exponential decay,
\emph{Invent. Math.} \textbf{241} (2025), 465--508.
\href{https://doi.org/10.1007/s00222-025-01340-1}
{doi:10.1007/s00222-025-01340-1}.

\bibitem{Meshkov}
V.~Z. Meshkov,
On the possible rate of decay at infinity of solutions
of second order partial differential equations,
\emph{Math. USSR-Sb.} \textbf{72} (1992), 343--361.

\bibitem{Nadirashvili}
N.~S. Nadirashvili,
On the length of the nodal curve of an eigenfunction
of the Laplace operator,
\emph{Uspekhi Mat. Nauk} \textbf{43} (1988), no.~4, 219--220.

\bibitem{NPS}
F.~Nazarov, L.~Polterovich, and M.~Sodin,
Sign and area in nodal geometry of Laplace eigenfunctions,
\emph{Amer. J. Math.} \textbf{127} (2005), 879--910.

\bibitem{OAsurface}
OpenAI,
Sharp nodal length on smooth surfaces,
preprint, September 23, 2026.

\bibitem{Rockafellar}
R. T. Rockafellar,
Second-order convex analysis,
\emph{J. Nonlinear Convex Anal.} \textbf{1} (2000), 1--16.

\bibitem{RF}
G.~Roy-Fortin,
Nodal sets and growth exponents of Laplace eigenfunctions
on surfaces,
\emph{Anal. PDE} \textbf{8} (2015), 223--255.

\bibitem{XYZ}
L. Xu, S.-T. Yau, and C. Zhang,
Nodal sets of Laplace eigenfunctions:
sharp exponents in polynomial upper bounds
for the Hausdorff measure,
preprint (2026),
\href{https://arxiv.org/abs/2612.37358}{arXiv:2612.37358}.

\bibitem{Yau}
S.-T. Yau,
Problem section,
in \textit{Seminar on Differential Geometry},
Ann. of Math. Stud., vol.~102,
Princeton Univ. Press, Princeton, NJ, 1982, 669--706.

\bibitem{Zhu}
J. Zhu,
Quantitative uniqueness of elliptic equations,
\emph{Amer. J. Math.} \textbf{138} (2016), 733--762.
\end{thebibliography}
\end{document}